\documentclass[12pt,noamsfonts,a4paper]{amsart}

\usepackage[
left=1in,
right=1in,
top=1in,
bottom=1in
]{geometry}

\usepackage[dvipsnames]{xcolor}

\usepackage[T1]{fontenc}
\usepackage{iftex}
\ifPDFTeX
\usepackage[utf8]{inputenc}
\fi

\usepackage{mathtools}

\usepackage[cmintegrals,cmbraces]{newtxmath}
\usepackage[lining,type1]{ebgaramond}
\usepackage{ebgaramond-maths}

\usepackage{tikz}
\usetikzlibrary{arrows.meta,decorations.pathreplacing}

\makeatletter
\DeclareSymbolFont{ntxletters}{OML}{ntxmi}{m}{it}
\SetSymbolFont{ntxletters}{bold}{OML}{ntxmi}{b}{it}
\re@DeclareMathSymbol{\partial}{\mathord}{ntxletters}{"40}
\re@DeclareMathSymbol{\epsilon}{\mathord}{ntxletters}{"0F}
\re@DeclareMathSymbol{\wp}{\mathord}{ntxletters}{"7D}
\re@DeclareMathSymbol{\lhook}{\mathrel}{ntxletters}{"2C}
\re@DeclareMathSymbol{\rhook}{\mathrel}{ntxletters}{"2D}
\makeatother

\ifXeTeX
\usepackage{microtype}
\AtBeginDocument{\emergencystretch=3em}
\else
\usepackage[tracking]{microtype}
\fi

\usepackage{etoolbox}
\usepackage{enumitem}

\usepackage{tocvsec2}

\makeatletter
\renewcommand{\l@subsection}{%
	\@tocline{2}{0pt}{2em}{5pc}{}%
}

\patchcmd{\@tocline}{\hfil\hbox to\@pnumwidth}{%
	\nobreak\kern.5em%
	\leaders\hbox to .55em{\hss{\color{black!45}\footnotesize.}\hss}\hfill
	\hbox to\@pnumwidth%
}{}{\PackageWarning{toc}{Could not set the dot leaders}}
\makeatother

\setlist[1]{
	labelindent=\parindent,
	labelsep=0.5em
}

\setlist[enumerate,1]{
	label={\upshape(\roman*)},
	ref={\upshape(\roman*)}
}

\setlist[enumerate]{
	leftmargin=*,
	itemsep=2pt
}

\setlist[itemize,1]{
	leftmargin=2em,
	itemsep=2pt,
	label={---}
}

\usepackage[all,cmtip]{xy}

\usepackage[hyperfootnotes=false,breaklinks=true]{hyperref}
\hypersetup{
	colorlinks=true,
	allcolors=blue,
	urlcolor=[rgb]{0.04,0.22,0.56},
	linktoc=all,
	pdftitle={The Jordan property and Galois descent},
	pdfauthor={Egor Yasinsky},
	pdfborder={0 0 0}
}

\numberwithin{equation}{section}

\makeatletter
\renewcommand{\@seccntformat}[1]{%
	\protect\textup{%
		\protect\@secnumfont
		\ifstrequal{#1}{subsection}{%
			\bfseries
		}{}%
		\csname the#1\endcsname
		\protect\@secnumpunct
	}%
}
\makeatother

\newtheoremstyle{french}
{8pt plus 2pt minus 2pt}  
{8pt plus 2pt minus 2pt}  
{\itshape}              
{0pt}                   
{\normalfont\bfseries}  
{.\nobreakspace\textemdash} 
{0.5em}                 
{}                      

\newtheoremstyle{frenchdefinition}
{8pt plus 2pt minus 2pt}
{8pt plus 2pt minus 2pt}
{\normalfont}
{0pt}
{\normalfont\bfseries}
{.\nobreakspace\textemdash}
{0.5em}
{}

\theoremstyle{french}

\newtheorem{Theorem}[subsection]{Theorem}
\newtheorem{Lemma}[subsection]{Lemma}
\newtheorem{Proposition}[subsection]{Proposition}
\newtheorem{Corollary}[subsection]{Corollary}

\newtheorem{maintheorem}{Theorem}

\theoremstyle{frenchdefinition}

\newtheorem{Definition}[subsection]{Definition}
\newtheorem{Remark}[subsection]{Remark}
\newtheorem{Example}[subsection]{Example}

\DeclareMathOperator{\Bir}{Bir}
\DeclareMathOperator{\BirDiff}{BirDiff}
\DeclareMathOperator{\Diff}{Diff}
\DeclareMathOperator{\TorsionSet}{\mathcal T}
\DeclareMathOperator{\Ram}{\mathcal R}
\DeclareMathOperator{\SO}{SO}
\DeclareMathOperator{\charact}{char}
\DeclareMathOperator{\Spec}{Spec}
\DeclareMathOperator{\Pic}{Pic}
\DeclareMathOperator{\Aut}{Aut}
\DeclareMathOperator{\diag}{diag}
\DeclareMathOperator{\PGL}{PGL}
\DeclareMathOperator{\GL}{GL}
\DeclareMathOperator{\lcm}{lcm}
\DeclareMathOperator{\Br}{Br}
\DeclareMathOperator{\Gal}{Gal}
\DeclareMathOperator{\NS}{NS}
\DeclareMathOperator{\Res}{R}
\DeclareMathOperator{\Cohom}{H}

\DeclareMathOperator{\Heis}{\mathcal H}
\DeclareMathOperator{\Jord}{J}
\DeclareMathOperator{\Jac}{Jac}
\DeclareMathOperator{\ord}{ord}

\DeclareSymbolFont{fieldletters}{T1}{LibertinusSerif-TLF}{sb}{n}
\DeclareSymbolFontAlphabet{\mathfield}{fieldletters}

\newcommand{\CC}{\mathfield{C}}
\newcommand{\QQ}{\mathfield{Q}}

\newcommand{\KK}{\mathfield{K}}
\newcommand{\LL}{\mathfield{L}}
\newcommand{\FF}{\mathfield{F}}
\newcommand{\kk}{\mathfield{k}}
\newcommand{\RR}{\mathfield{R}}
\newcommand{\ZZ}{\mathfield{Z}}

\newcommand{\PP}{\mathbb P}
\newcommand{\Sphere}{\mathbb{S}}

\newcommand{\ThetaG}{\mathcal G}

\newcommand{\iso}{\stackrel{\sim}{\longrightarrow}}

\usepackage[cal=euler]{mathalpha}
\newcommand{\OOO}{\mathcal{O}}
\newcommand{\LLL}{\mathcal{L}}

\newcommand{\MMM}{\mathcal{M}}

\makeatletter

\renewcommand{\maketitle}{%
	\begin{center}
		\rule{\textwidth}{0.4pt}
		\vspace{0.8em}
		{\LARGE\@title\par}
		\vspace{0.8em}
		{\itshape by\par}
		\vspace{0.8em}
		{\large\authors\par}
		\vspace{1.2em}
		\rule{0.52\textwidth}{0.4pt}
	\end{center}
	\vspace{2em}
	\noindent\hfill\textit{To the memory of Yuri G. Zarhin}\par
	\vspace{2em}
	\@setabstract
	\@adminfootnotes
	\vspace{1.15em}
}

\makeatother

\title[The Jordan property and Galois descent]
{The Jordan property and Galois descent}

\author{Egor Yasinsky}

\address{
	Egor Yasinsky,
	L'Institut de Math\'ematiques de Bordeaux,
	Universit\'e de Bordeaux,
	351 Cours de la Lib\'eration,
	33405 Talence Cedex,
	France
}

\email{egor.yasinsky@u-bordeaux.fr}


\begin{document}
	\raggedbottom
	
	\thispagestyle{empty}
	
	\begin{abstract}
		We characterize the fields of characteristic zero over which
		every surface has a Jordan group of birational automorphisms.
		Over any field satisfying this criterion, a threefold has
		the same property unless it is birational to a conic bundle
		over a torsor under an abelian surface.
		Over the real numbers, we obtain an exact geometric criterion
		in terms of the maximal rationally connected fibration and
		the action of complex conjugation on the N\'eron--Severi
		group of its base.
		We also construct a smooth projective real fourfold whose
		group of birational diffeomorphisms is not Jordan.
	\end{abstract}
	
	\maketitle
	\maxtocdepth{section}
	\tableofcontents
	\thispagestyle{empty}
	
	\section{The Jordan property}\label{sec:intro}
	
	One of Yuri Zarhin's remarkable contributions to birational geometry
	is the discovery of non-Jordan groups of birational transformations.
	Varieties over non-algebraically closed fields have also played a
	prominent role in his work. In this paper, we bring these two themes
	together by studying the behavior of the Jordan property under
	Galois descent.
	
	Unless otherwise stated, $\kk$ is a field of characteristic zero with
	algebraic closure $\overline\kk$. Varieties are geometrically integral,
	and maps are defined over the ground field unless otherwise indicated.
	By an \emph{elliptic curve} over $\kk$ we mean a smooth projective
	curve of genus one equipped with a distinguished $\kk$-rational
	point, which we denote by $0$ or $O$. A curve of genus one need not
	have a $\kk$-rational point.
	
	\medskip
	
	For a variety $X$ over $\kk$ we have
	\[
	\Bir(X)=\Bir(X_{\overline\kk})^{\Gamma_\kk},
	\qquad \Gamma_\kk=\Gal(\overline\kk/\kk).
	\]
	It is obvious that the Jordan property passes to subgroups. Can $\Bir(X)$ be Jordan
	when $\Bir(X_{\overline\kk})$ is not? The goal of this paper is to address this question in several settings.
	
	\medskip
	
	We first recall some standard terminology.
	\begin{Definition}[{\cite[Definition 2.1]{Popov2011}}]\label{def:jordan}
		A group $\Gamma$ is \emph{Jordan} (or \emph{enjoys the Jordan property}) if there is an integer $\Jord$
		such that every finite subgroup $G\subseteq\Gamma$ has a normal
		abelian subgroup of index at most $\Jord$. The least such integer
		is the \emph{Jordan constant} $\Jord(\Gamma)$. We put
		$\Jord(\Gamma)=\infty$ if no such integer exists.
	\end{Definition}
	
	In proving the Jordan property, it suffices to find an abelian
	subgroup $A$ of bounded index in each finite subgroup $G$.
	Indeed, if $[G:A]=m$, then the kernel of the action of $G$
	on the left cosets of $A$ is
	\[
	\bigcap_{g\in G}gAg^{-1},
	\]
	a normal abelian subgroup of $G$ of index at most $m!$.
	We shall use this observation without further mention.
	
	\subsection{Surfaces and rational torsion}\label{sec:intro-surfaces}
	
	The automorphism group of a projective $\kk$-variety is Jordan by
	\cite[Theorem~1.6]{MengZhang2018}. Thus, passing to a smooth projective
	model gives the same conclusion for the birational automorphism
	group of any curve. Over an algebraically closed field, the
	surfaces with non-Jordan birational automorphism groups are precisely
	those birational to $E\times\PP^1$ for an elliptic curve $E$,
	by Popov \cite[Theorem~2.32]{Popov2011} and Zarhin
	\cite[Theorem~1.2]{Zarhin2014}.
	More generally, Zarhin proved the following result.
	
	\begin{Theorem}[{\cite[Corollary~1.4]{Zarhin2014}}]\label{thm:zarhin}
		Let $A$ be an abelian variety and $Y$ a rational variety
		over an algebraically closed field of characteristic zero.
		If both have positive dimension, then $\Bir(A\times Y)$
		is not Jordan.
	\end{Theorem}
	
	For an elliptic curve $E$ and $Y=\PP^1$, Zarhin uses Mumford's famous
	\emph{theta group} of $\OOO_E(n[0])$ to lift translations by $E[n]$
	to a faithful birational action of the finite Heisenberg group $\Heis_n$
	on $E\times\PP^1$. Every abelian subgroup of $\Heis_n$ has
	index at least $n$. Since $n$ is arbitrary, this rules out the Jordan property. We recall this construction in
	\S\S\ref{ex: abstract Heisenberg}--\ref{ex: Mumford theta}.
	
	\medskip
	
	The author's starting point was the somewhat naive observation that Zarhin's construction
	cannot be carried out unchanged over $\RR$. Indeed, the group $E(\RR)$
	has one or two connected components, each a circle
	\cite[Proposition~1.1]{GrossHarris}. Thus every finite subgroup of
	$E(\RR)$ has a cyclic subgroup of index at most two. For $n>2$,
	the translations by $(\ZZ/n\ZZ)^2$ required on the base are
	therefore unavailable.
	Of course, the failure of Zarhin's construction alone
	does not imply the Jordan property. What makes the previous
	observation useful is that it imposes a restriction on
	the action of an arbitrary finite group of birational
	transformations on the base of the ruling.
	
	\medskip
	
	It will be convenient to introduce the following notion.
	
	\begin{Definition}
		For an
		elliptic curve $E$ over $\kk$, put
		\[
		\TorsionSet_\kk(E)=
		\{n\geq 1\mid E[n](\overline\kk)=E[n](\kk)\}.
		\]
		We say that a field $\kk$ is \emph{$\TorsionSet$-finite}
		if $\TorsionSet_\kk(E)$ is finite for every elliptic
		curve $E$ over $\kk$.
	\end{Definition}
	
	\begin{Example}\label{ex: T-finite fields}
		Here are some examples.
		\begin{enumerate}[labelindent=0pt,leftmargin=*]
			\item The field $\RR$ is $\TorsionSet$-finite, although every real
			elliptic curve $E$ has real points of every finite order.
			In fact, $\TorsionSet_\RR(E)=\{1\}$ if $E(\RR)$ is connected
			and $\TorsionSet_\RR(E)=\{1,2\}$ otherwise
			\cite[Proposition~1.1]{GrossHarris}.
			
			\item More generally, every field with only finitely many roots of
			unity is $\TorsionSet$-finite by the Weil pairing
			\cite[Corollary~III.8.1.1]{Silverman}
			(see also Lemma~\ref{lem: genus one cyclic}).
			Examples include formally real fields, finitely generated
			extensions of $\QQ$ and finite extensions of $\QQ_p$.
			
			Finiteness of the group
			of roots of unity
			is only one sufficient condition for $\TorsionSet$-finiteness.
			For instance, let $\FF$ be a number field and let
			$\kk=\FF(\mu_\infty)$ be its cyclotomic closure.
			Although~$\kk$ contains all roots of unity, $A(\kk)_{\mathrm{tors}}$
			is finite for every abelian variety $A$ over $\kk$.
			Indeed, $A$ is defined over a number field $\FF'$ with
			$\FF\subseteq \FF'\subseteq\kk$, and Ribet's theorem
			\cite[Theorem~1]{Ribet1981} applies since $\FF'(\mu_\infty)=\kk$.
		\end{enumerate}
	\end{Example}
	
	The following criterion makes our previous observation more precise. 
	
	\begin{maintheorem}\label{thm:surface-criterion}
		The following conditions on $\kk$ are equivalent.
		\begin{enumerate}
			\item $\Bir(X)$ is Jordan for every surface $X$ over $\kk$.
			\item $\Bir(E\times\PP^1)$ is Jordan for every elliptic curve $E$ over $\kk$.
			\item The field $\kk$ is \emph{$\TorsionSet$-finite}.
		\end{enumerate}
	\end{maintheorem}
	
	Theorem~\ref{thm: jordan surfaces} gives an explicit bound on the least index of an abelian subgroup
	in any finite subgroup of $\Bir(X)$ when $X$ is a surface ruled over a curve of genus one and $\kk$ has
	only finitely many roots of unity.
	
	\subsection{Threefolds}\label{sec:intro-threefolds}
	
	Extending the criterion of Popov and Zarhin, Prokhorov and Shramov obtained
	the following classification \cite[Theorem~1.8]{ProkhorovShramov2018}.
	\begin{Theorem}\label{thm: PS threefolds}
		Let $X$ be a threefold over an algebraically closed field of
		characteristic zero. Then $\Bir(X)$ is not Jordan if and only if
		$X$ is birational to $E\times\PP^2$ for an elliptic curve $E$,
		or to $S\times\PP^1$, where $S$ is one of the following surfaces.
		\begin{itemize}
			\item An abelian surface.
			\item A bielliptic surface.
			\item A surface of Kodaira dimension one for which the
			Jacobian fibration of the pluricanonical fibration is locally trivial in the
			Zariski topology.
		\end{itemize}
	\end{Theorem}
	
	Our second result shows that most cases from this theorem do not occur for $\TorsionSet$-finite fields.
	
	\begin{maintheorem}\label{thm:threefold-reduction}
		Suppose that $\kk$ is a $\TorsionSet$-finite field.
		If $X$ is a threefold over $\kk$ and $\Bir(X)$ is not Jordan,
		then the base of its maximal rationally connected (MRC) fibration admits a smooth projective model $S$ which
		is a torsor under an abelian surface over $\kk$. The smooth
		projective model of the generic fiber of $X\dashrightarrow S$
		is a conic split over $\overline\kk(S_{\overline\kk})$.
		
		This case occurs over $\RR$. For every complex elliptic curve
		$E$, the threefold
		\[
		\bigl(\Res_{\CC/\RR}E\bigr)\times\PP^1_{\RR}
		\]
		has a non-Jordan group of real birational transformations.
	\end{maintheorem}
	
	Here, as usual, $\Res_{\CC/\RR}$ denotes the Weil restriction of scalars. 
	
	\subsection{Real conic bundles}\label{sec:intro-real}
	
	Over $\RR$, we can be even more precise and determine which of the threefolds described in
	Theorem~\ref{thm:threefold-reduction} have non-Jordan birational automorphism groups. In the following theorem we take the MRC base to be smooth
	and projective, and geometrically minimal if it is a surface.
	We call an irreducible subvariety of a complexification
	\emph{real} if it is invariant under complex conjugation.
	It need not have real points. We take sections and pullbacks of divisors on any smooth
	projective resolution $\pi\colon\widetilde X\to S$ of the
	MRC fibration. A \emph{rational section} of $\pi_{\CC}$ is
	a rational map
	$s\colon S_{\CC}\dashrightarrow\widetilde X_{\CC}$ such that
	$\pi_{\CC}\circ s=\mathrm{id}_{S_{\CC}}$ on a dense open
	subset of $S_{\CC}$. Such a section exists if and only if
	the generic fibre of $\pi_{\CC}$ has a $\CC(S_{\CC})$-point.
	
	\begin{maintheorem}\label{thm:real-threefold-classification}
		Let $X$ be a real threefold and let
		$\pi\colon X\dashrightarrow S$ be its MRC fibration.
		Then $\Bir_{\RR}(X)$ is not Jordan if and only if $S$ is
		a surface and the following conditions hold.
		\begin{enumerate}
			\item $S$ is a torsor under a real abelian surface $A$.
			\item The fibration $\pi_{\CC}$ has a rational section.
			For every real irreducible curve $B\subset S_{\CC}$,
			the divisor $\pi_{\CC}^*B$ has a real component of
			multiplicity one dominating $B$.
			\item Complex conjugation acts nontrivially on $\NS(S_{\CC})$.
		\end{enumerate}
	\end{maintheorem}
	
	The examples in \S\ref{rem: real classification conditions}
	show that the three conditions are independent.
	
	\medskip
	
	 In what follows, we denote by $\Sphere^k$ the $k$-dimensional sphere, and by $\mathbb{T}^k=(\Sphere^1)^k$ the $k$-dimensional torus (both viewed as differentiable manifolds). The following corollary will be
	proved in \S\ref{sec:real-examples}.
	
	\begin{Corollary}\label{cor:real-forms}
		There exist two real forms $X_1$ and $X_2$ of the same smooth
		projective complex threefold such that both $X_1(\RR)$ and
		$X_2(\RR)$ are diffeomorphic to $\mathbb{T}^3$, while
		$\Bir_{\RR}(X_1)$ is Jordan and $\Bir_{\RR}(X_2)$ is not.
	\end{Corollary}
	
	\begin{Remark}
		Condition~\textup{(ii)} of
		Theorem~\ref{thm:real-threefold-classification}
		admits a reformulation in terms of the Brauer
		group. Let $\alpha\in\Br(\RR(S))[2]$ be the Brauer class
		of the generic (fibre) conic. Then \textup{(ii)} is equivalent to
		\[
		\alpha\in\Br_1(S)=
		\ker\bigl(\Br(S)\to\Br(S_{\CC})\bigr)
		\subseteq\Br(\RR(S)).
		\]
		In other words, the generic conic splits over
		$\CC(S_{\CC})$ and its Brauer class is unramified
		on $S$. See Corollary~\ref{cor: geometric ramification criterion}
		and \cite[Theorem~3.7.3 and \S 10.2.1]{ColliotTheleneSkorobogatov2021}.
	\end{Remark}
	
	\subsection{Birational diffeomorphisms}\label{sec:intro-birdiff}
	
	Consider the following element of the real plane Cremona group.
	For $[x:y:z]\in\PP^2$ put $r=x^2+y^2$ and
	\[
	a=z^4-r^2,\qquad b=2rz^2,\qquad c=z^4+r^2.
	\]
	The quintic transformation
	\[
	f\colon [x:y:z]\longmapsto[ax+by:bx-ay:cz]
	\]
	is an involution whose only proper base points are $[1:\pm i:0]$.
	It therefore induces a diffeomorphism of $\PP^2(\RR)$.
	In the terminology of Blanc and
	Mangolte, $f$ is a special quintic transformation
	\cite[Example~3.3 and Lemma~3.5(5)]{BlancMangolte2014}. This map is a typical example of a \emph{birational diffeomorphism} (see, e.g., \cite{AkbulutKing1981, KollarMangolte2009, BlancMangolte2014}).
	
	\begin{Definition}\label{def:birdiff}
		Let $X$ and $Y$ be smooth projective real varieties with nonempty
		real loci. A \emph{birational diffeomorphism} is a real birational
		map $f\colon X\dashrightarrow Y$ such that $f$ is defined at every
		point of $X(\RR)$ and $f^{-1}$ at every point of $Y(\RR)$.
		We denote the group of birational diffeomorphisms of $X$ by
		$\BirDiff_{\RR}(X)$.
	\end{Definition}
	
	By Zariski density, restriction to real points gives an embedding
	\begin{equation}\label{eq:restriction-real}
		\BirDiff_{\RR}(X)
		\hookrightarrow \Diff(X(\RR)).
	\end{equation}
	
	For every closed surface $M$, the group $\Diff(M)$ is Jordan. Indeed, 
	following Mundet i Riera \cite[proof of Theorem~1.3]{Mundet2010},
	one averages a Riemannian metric over a finite group to obtain
	an invariant conformal structure. It suffices to treat the connected case. 
	Using the orientation double cover when necessary
	\cite[Theorems~15.41--15.42]{Lee2013}, one reduces, after passing to a subgroup of
	bounded index, to holomorphic actions on compact Riemann surfaces of fixed genus, where the result is classical. 
	
	\medskip
	
	In dimension three, however, we rely on the much deeper result of Bruno Zimmermann, whose proof
	uses Perelman's geometrization theorem. 
	\begin{Theorem}[{\cite[Theorem~1]{Zimmermann2014}}]\label{thm:zimmermann}
		For every compact smooth three-manifold $M$, the group
		$\Diff(M)$ is Jordan.
	\end{Theorem}
	
	In view of \eqref{eq:restriction-real}, we obtain the following
	corollary in dimensions two and three.
	
	\begin{Corollary}\label{prop: real threefold birdiff Jordan}
		Let $X$ be a smooth projective real surface or threefold with
		$X(\RR)\ne\varnothing$. Then $\BirDiff_{\RR}(X)$ is Jordan.
	\end{Corollary}
	
	In particular, for $X=(\Res_{\CC/\RR}E)\times\PP^1_{\RR}$ in
	Theorem~\ref{thm:threefold-reduction}, the group $\BirDiff_{\RR}(X)$
	is Jordan, whereas $\Bir_{\RR}(X)$ is not. As we will see, replacing the projective
	line by a suitable real quadric surface changes the answer. Adapting Zarhin's approach to the topological setting, Csik\'os, Pyber and
	Szab\'o proved that $\Diff(\mathbb{T}^2\times \Sphere^2)$
	is not Jordan \cite[Theorem~1]{CsikosPyberSzabo2014}.
	The same phenomenon occurs for birational diffeomorphisms of a
	fixed algebraic model.
	
	\begin{maintheorem}\label{thm:birdiff}
		Let $E$ be a complex elliptic curve and put
		\[
		A=\Res_{\CC/\RR}E,\qquad Q=\Res_{\CC/\RR}\PP^1_{\CC},
		\qquad X=A\times Q.
		\]
		Then $X(\RR)$ is diffeomorphic to $\mathbb{T}^2\times \Sphere^2$, and
		$\BirDiff_{\RR}(X)$ is not Jordan.
	\end{maintheorem}
	
	\subsection{Further remarks and questions}\label{sec:further-remarks}
	
	It is well known that in positive characteristic the Jordan property may fail even
	for the projective line \cite[Example~2.7]{BandmanZarhin2023}. 
	However, over a finite field, Prokhorov and Shramov proved that the
	plane Cremona group is Jordan
	\cite[Theorem~1.2]{ProkhorovShramov2023}; see also \cite{Vikulova2023, ChenShramov2024}.
	Zaitsev has recently extended the result of Prokhorov and
	Shramov to all surfaces over finite fields
	\cite[Theorem~1.1]{Zaitsev2026}. Combining his theorem with
	a variant of his Lemma~4.1, we obtain the following analogue
	of Theorem~\ref{thm:surface-criterion}.  The proof is given in
	\S\ref{sec:positive-characteristic}.
	
	\begin{Corollary}\label{cor:positive-characteristic}
		Let $\kk$ be a field of positive characteristic.
		The following conditions are equivalent.
		\begin{enumerate}
			\item $\Bir_\kk(X)$ is Jordan for every surface $X$ over $\kk$.
			\item $\Bir_\kk(\PP^2)$ is Jordan.
			\item $\kk$ is finite.
		\end{enumerate}
	\end{Corollary}
	
	At the same time, even when $\kk$ is finite, $\Bir_\kk(\PP^d)$ is not Jordan
	for $d\geq 3$ \cite[Theorem~1.3]{Zaitsev2026}. This may be again compared against our Theorem \ref{thm:threefold-reduction}.
	
	\medskip
	
	In this paper, we have not sought the greatest possible generality and restricted ourselves to cases in which the
	criteria seem to us easy to state and have a clear geometric
	meaning. For a fixed $d\geq 3$, it is nevertheless natural to
	ask which fields $\kk$ of characteristic zero have the
	property that $\Bir(X)$ is Jordan for every $d$-dimensional
	variety $X$ over $\kk$. Is there an arithmetic criterion
	for this property? In view of
	Theorem~\ref{thm:surface-criterion}, does it suffice to test
	this property on the products $A\times\PP^1$, where $A$
	runs through the abelian varieties of dimension $d-1$
	over $\kk$?
	Finally, when $\Bir(A\times\PP^1)$ is Jordan, can one bound its
	Jordan constant in terms of $\dim A$ and arithmetic
	invariants of $A$ over $\kk$?
	
	\medskip 
	
	Also notice that birational diffeomorphisms are a special case
	of the more general notion of \emph{birational permutations}
	considered by Cantat \cite{Cantat2009} in the context of
	projective spaces over finite fields.
	Given a variety $X$ over a field $\kk$, denote by
	$\operatorname{BBir}_{\kk}(X)$ the subgroup of $\Bir_{\kk}(X)$
	consisting of those transformations $g$ for which both
	$g$ and $g^{-1}$ are defined at every $\kk$-point of $X$.
	It would be interesting to obtain arithmetic
	criteria on the field $\kk$ ensuring that
	$\operatorname{BBir}_{\kk}(X)$ is Jordan for every smooth
	projective variety $X$ of a given dimension over $\kk$
	with $X(\kk)\ne\varnothing$.
	Conversely, given a field $\kk$, what is the least
	dimension $\delta(\kk)$ of such a variety $X$ for which
	$\operatorname{BBir}_{\kk}(X)$ is not Jordan?
	We put $\delta(\kk)=\infty$ if no such variety exists.
	By Corollary~\ref{prop: real threefold birdiff Jordan}
	and Theorem~\ref{thm:birdiff}, we have $\delta(\RR)=4$.
	Which values can $\delta(\kk)$ take?
	In particular, can it be arbitrarily large but finite?
	
	\subsection*{Acknowledgements}
	
	Many results in this paper concerning the Jordan property of birational automorphism groups were already known to me in the real case when I was a PhD student. It was also during this period that I first met Professor Zarhin at the Globus Seminar of the Independent University of Moscow, where he gave a talk on the Jordan property.
	
	I am grateful to Constantin Shramov for his persistent encouragement over the years to bring this project to completion and for the many fruitful discussions we had along the way. OpenAI's ChatGPT was used to help refine the ideas underlying some of the proofs in dimension three and, ultimately, to extend these arguments to a broader class of ground fields.
	
	\section{Symplectic pairs and theta-extensions}\label{sec:pairings}
	
	A key ingredient in Zarhin’s construction of non-Jordan groups is the lifting of translations of the base to automorphisms of a line bundle. In our setting, we shall need to determine which translations admit lifts of finite order and when two such lifts commute. We first consider these questions for central extensions of abelian groups.
	
	\subsection{Finite lifts and the Jordan constant}\label{sec:finite-lifts}
	
	A \emph{theta-extension} of an abelian group $A$ is a central
	extension
	\[
	1\longrightarrow\Lambda\longrightarrow\Theta
	\overset{\pi}{\longrightarrow}A\longrightarrow0.
	\]
	The commutator of two elements $g,h\in\Theta$, to be considered as \emph{lifts}, depends only on
	their images $a,b\in A$. This gives the alternating bilinear
	\emph{commutator pairing}
	\[
	e\colon A\times A\longrightarrow\Lambda,
	\qquad e(a,b)=[g,h].
	\]
	Extending the terminology of \cite[\S 7]{BandmanZarhin2023},
	we call $(A,e)$ a \emph{symplectic pair} with values in
	$\Lambda$. Its kernel is
	\[
	\ker(e)=\{a\in A\mid e(a,b)=1\text{ for every }b\in A\}.
	\]
	Thus $\pi^{-1}(\ker(e))=Z(\Theta)$ is the centre. 
	For a subgroup $F\subseteq A$, write $e|_F$ for the
	restriction of $e$ to $F\times F$. We say that $F$ is
	\emph{isotropic} if $e|_F$ is trivial.
	
	\begin{Remark}\label{rem: isotropic subgroups}
		Let $G\subseteq\Theta$ be a finite subgroup and put
		$F=\pi(G)$ and $C=G\cap\Lambda$. We have a central
		extension of finite groups
		\[
		1\longrightarrow C\longrightarrow G
		\overset{\pi}{\longrightarrow}F\longrightarrow0.
		\]
		By definition of the commutator pairing, taking inverse
		images in $G$ gives a bijection between the isotropic
		subgroups of $F$ and the abelian subgroups of $G$
		containing $C$. Moreover, all the latter are normal
		in $G$, since $F$ is abelian.
		
		Now every abelian subgroup $H\subseteq G$ has isotropic
		image and satisfies
		\[
		[G:H]=[F:\pi(H)]\,[C:C\cap H]\geqslant[F:\pi(H)].
		\]
		Thus the least index of an abelian subgroup of $G$
		equals the least index of an isotropic subgroup of $F$.
		In particular, this index is attained by a normal
		abelian subgroup of $G$.
	\end{Remark}
	
	The following variant of
	\cite[Theorem~7.17]{BandmanZarhin2023} takes account of
	the possible absence of lifts of finite order.
	
	\begin{Theorem}\label{thm:finite-lifts}
		Let $B\subseteq A$ consist of the elements admitting
		lifts of finite order to $\Theta$. Then $B$ is a subgroup
		and $\Jord(\Theta)$ is the supremum, over all finite
		subgroups $F\subseteq B$, of the least index of an
		isotropic subgroup of $F$.
		
		If the values of $e|_F$ generate a cyclic group for every
		such $F$, as is the case for $\Lambda=\kk^*$, then
		\begin{equation}\label{eq:finite-lift-index}
			\Jord(\Theta)=\sqrt{[B:\ker(e|_B)]},
		\end{equation}
		where an infinite index gives $\Jord(\Theta)=\infty$.
	\end{Theorem}
	\begin{proof}
		We first claim that any finite collection of elements
		of finite order in $\Theta$ generates a finite group.
		Indeed, let $G=\langle g_1,\ldots,g_r\rangle$, where
		$g_i$ has order $n_i$. Since all commutators are central,
		we have
		$
		[g_i,g_j]^{n_i}=[g_i^{n_i},g_j]=1.
		$
		Thus
		$
		[G,G]=\langle[g_i,g_j]\mid 1\leqslant i<j\leqslant r\rangle
		$
		is a finitely generated abelian torsion group, hence finite.
		The same holds for $G/[G,G]$, since it is generated by
		the images of the~$g_i$. This proves the claim.
		It follows that the elements of finite order in $\Theta$
		form a subgroup, and so does their image $B$ in $A$.
		Moreover, every finite subgroup $F\subseteq B$ is the
		image of a finite subgroup of $\Theta$. Indeed, it suffices
		to choose lifts of finite order of a set of generators of
		$F$ and apply the claim. The first assertion now follows
		from Remark~\ref{rem: isotropic subgroups}.
		
		\medskip
		
		Suppose now that the values of $e|_F$ generate a cyclic
		group for every finite subgroup $F\subseteq B$.
		Fix such an $F$ and put $\Lambda_F=\langle e(F,F)\rangle$.
		Since $e(a,b)^{|F|}=e(|F|a,b)=1$ for all $a,b\in F$,
		the group $\Lambda_F$ is finite. Choose an embedding
		$\iota\colon\Lambda_F\hookrightarrow\CC^*$.
		The alternating bilinear pairing
		\[
		e_F\colon F\times F\longrightarrow\CC^*,
		\qquad (a,b)\longmapsto\iota(e(a,b)),
		\]
		has the same kernel and the same isotropic subgroups
		as $e|_F$. Thus, by \cite[Lemma~7.7]{BandmanZarhin2023},
		the least index of an isotropic subgroup of $F$ is
		$\sqrt{[F:\ker(e|_F)]}$.
		
		\medskip
		
		Put $R=\ker(e|_B)$. By the first part of the theorem,
		it remains to show that
		\[
		\sup_{\substack{F\subseteq B\\ F\text{ finite}}}
		[F:\ker(e|_F)]=[B:R].
		\]
		Since $F\cap R\subseteq\ker(e|_F)$, we have
		\[
		[F:\ker(e|_F)]\leq [F:F\cap R]\leq[B:R].
		\]
		For the reverse inequality, fix a positive integer
		$s\leqslant[B:R]$ and choose $b_1,\ldots,b_s\in B$
		distinct modulo~$R$. Since $b_i-b_j\notin R$ for $i<j$,
		there exists $c_{ij}\in B$ such that
		$e(b_i-b_j,c_{ij})\ne1$. Let $F$ be the subgroup
		generated by the $b_i$ and $c_{ij}$.
		Being a finitely generated abelian torsion group, $F$ is
		finite. Since $c_{ij}\in F$, we have
		$b_i-b_j\notin\ker(e|_F)$ for every $i<j$. Thus the $b_i$
		remain distinct modulo $\ker(e|_F)$, giving
		$
		[F:\ker(e|_F)]\geqslant s.
		$
		If $[B:R]$ is finite, take $s=[B:R]$. Otherwise, $s$
		can be arbitrarily large. This proves
		\eqref{eq:finite-lift-index}.
	\end{proof}
	
	\subsection{Heisenberg extensions}\label{ex: abstract Heisenberg}
	
	Write $\mu_n(\kk)$ for the group of $n$th roots of unity
	in $\kk$, $\mu(\kk)$ for their union over all $n$, and
	$\mu_n=\mu_n(\overline\kk)$. For $n\geq 2$, let $\Heis_n$ be the group of upper
	unitriangular $3\times3$ matrices over $\ZZ/n\ZZ$.
	The entries in positions $(1,2)$ and $(2,3)$ give a central
	extension of $(\ZZ/n\ZZ)^2$ with commutator pairing
	\[
	((a,b),(a',b'))\longmapsto ab'-a'b
	\]
	in the $(1,3)$-entry. This pairing is non-degenerate, so
	\eqref{eq:finite-lift-index} gives $\Jord(\Heis_n)=n$.
	For the general construction see \cite[\S 3]{Zarhin2014}.
	
	Conversely, let $\kk$ be algebraically closed and consider
	a theta-extension of $(\ZZ/n\ZZ)^2$ by $\kk^*$ with
	non-degenerate pairing. Choose lifts $u,v$ of a basis
	of $(\ZZ/n\ZZ)^2$. Since $u^n,v^n\in\kk^*$,
	we may rescale the lifts so that $u^n=v^n=1$.
	By non-degeneracy of the pairing, $\zeta=[u,v]$
	is a primitive $n$th root of unity.
	The relation $uv=\zeta vu$ gives an isomorphism
	\[
	\Heis_n\iso\langle u,v\rangle,\qquad
	\begin{pmatrix}1&a&c\\0&1&b\\0&0&1\end{pmatrix}
	\longmapsto\zeta^c v^b u^a.
	\]
	
	\subsection{Mumford's theta groups}\label{ex: Mumford theta}
	
	Let us recall Mumford's classical construction of theta
	groups \cite[\S 1]{Mumford1966}, paying particular attention
	to the case of a ground field which is not algebraically
	closed. In this setting it is natural to work with torsors under
	abelian varieties. Indeed, already in the case of surfaces,
	the base of a ruling may be a curve of genus one without
	a $\kk$-point. Such a curve admits no group structure
	over $\kk$, although its Jacobian still acts on it by
	translations. A similar situation will arise in
	Theorem~\ref{thm:threefold-reduction}, where the base of
	the MRC fibration is a torsor under an abelian surface.
	
	Over an algebraically closed field, choosing a point of
	a torsor identifies it with the corresponding abelian
	variety. Over $\kk$, such a point need not exist.
	Fortunately, Mumford's construction requires only the
	action by translations and makes no use of a distinguished
	origin. For the construction in this generality, see
	\cite[\S\S 2.2.3 and 2.3.7]{Olsson2012}. We briefly recall these constructions now. 
	
	\medskip
	
	Let $X$ be a torsor under an abelian variety $B$ over $\kk$,
	and let $\LLL$ be a line bundle on $X$. The action of $B$
	on $X$ gives, for each $x\in B(\kk)$, a translation
	$
	t_x\colon y\mapsto y+x
	$, where $y\in X$.
	We use the same notation after any extension of the ground
	field. Since $B$ is connected, the line bundles $t_x^*\LLL$
	are algebraically equivalent to $\LLL$.
	By the theorem of the square
	\cite[Theorem~2.9]{VanDerGeerMoonen}, we have
	\[
	t_{x+y}^*\LLL\otimes\LLL
	\simeq t_x^*\LLL\otimes t_y^*\LLL
	\qquad (x,y\in B(\overline\kk)).
	\]
	It follows that the morphism
	\[
	\phi_{\LLL}\colon B\longrightarrow\Pic^0_{X/\kk},
	\qquad x\longmapsto t_x^*\LLL\otimes\LLL^{-1},
	\]
	defined over $\kk$, is a homomorphism of abelian varieties.
	Put $K(\LLL)=\ker(\phi_{\LLL})$.
	
	\medskip
	
	The rational points of Mumford's \emph{theta group}
	$\ThetaG(\LLL)$ are given by
	\[
	\ThetaG(\LLL)(\kk)=
	\bigl\{(x,\varphi)\mid x\in K(\LLL)(\kk),\
	\varphi\colon\LLL\iso t_x^*\LLL\bigr\}.
	\]
	Since $(t_x^*\LLL)_y=\LLL_{y+x}$, the isomorphism
	$\varphi$ gives a lift of $t_x$ to the total space of
	$\LLL$, linear on the fibres. Composition of these lifts
	gives the multiplication law
	\[
	(x,\varphi)(y,\psi)
	=(x+y,t_y^*\varphi\circ\psi).
	\]
	See \cite[p.~289]{Mumford1966} and
	\cite[(8.1)]{VanDerGeerMoonen}.
	
	\medskip
	
	We claim that for every $x\in K(\LLL)(\kk)$,
	the translation $t_x$ admits a lift to $\LLL$
	defined over $\kk$.
	Indeed, since $X$ is proper and geometrically integral,
	the natural map
	$
	\Pic(X)\to\Pic_{X/\kk}(\kk)
	$
	is injective, even if $X(\kk)=\varnothing$
	\cite[(6.2)(i), pp.~88--89]{VanDerGeerMoonen}.
	Thus $\phi_{\LLL}(x)=0$ implies that
	$t_x^*\LLL\simeq\LLL$ over $\kk$.
	Moreover, any two such lifts differ by a scalar, since
	$
	\Aut_X(\LLL)=\Cohom^0(X,\OOO_X)^\times=\kk^*.
	$
	As scalar multiplications commute with all lifts,
	we obtain a theta-extension
	\[
	1\longrightarrow\kk^*
	\longrightarrow\ThetaG(\LLL)(\kk)
	\overset{\pi}{\longrightarrow}K(\LLL)(\kk)
	\longrightarrow0,
	\qquad \pi(x,\varphi)=x.
	\]

	Write $\LLL=\OOO_X(D)$, where $D$ is a Cartier divisor
	on $X$ defined over $\kk$. Then each isomorphism
	$\varphi\colon\LLL\iso t_x^*\LLL$ is given by multiplication
	by a rational function $f\in\kk(X)^*$ satisfying
	$
	\operatorname{div}(f)=D-t_x^*D.
	$
	As in Zarhin's construction \cite[\S\S 2, 4]{Zarhin2014},
	we obtain an embedding
	\[
	\ThetaG(\LLL)(\kk)\hookrightarrow\Bir_\kk(X\times\PP^1)
	\]
	by letting $(x,\varphi)$ act via
	$(y,z)\mapsto(y+x,f(y)z)$.
	
	\medskip
	
	Finally, we recall a few properties of the commutator
	pairing $e_{\LLL}$. These may be checked over
	$\overline\kk$, where a choice of a point identifies
	$X_{\overline\kk}$ with $B_{\overline\kk}$.
	Both $K(\LLL)$ and $e_{\LLL}$ depend only on the
	N\'eron--Severi class of $\LLL$, and
	$e_{\LLL^{-1}}=e_{\LLL}^{-1}$
	\cite[Lemma~7.15 and Proposition~8.6(ii)--(iii)]{VanDerGeerMoonen}.
	Moreover, for a line bundle $\LLL$ on $X_{\overline\kk}$
	and $\sigma\in\Gamma_\kk$, applying $\sigma$ to the
	commutator of two lifts gives
	\[
	e_{\sigma\LLL}(\sigma x,\sigma y)
	=\sigma(e_{\LLL}(x,y)).
	\]
	If $\phi_{\LLL}$ is an isogeny, then the commutator
	pairing $e_{\LLL}$ on $K(\LLL)(\overline\kk)$ is
	non-degenerate, even when $\LLL$ is not ample
	\cite[Definition~8.18 and Corollary~8.20]{VanDerGeerMoonen}.
	
	\medskip
	
	For an elliptic curve $E$ with origin $O$ and
	$\LLL=\OOO_E(n[O])$, $n\geq 2$, we have
	$K(\LLL)=E[n]$, since $\phi_{\OOO_E([O])}$ is an
	isomorphism \cite[Remark~2.11]{VanDerGeerMoonen}
	and $\phi_{\LLL}=n\phi_{\OOO_E([O])}$.
	Thus, over an algebraically closed field,
	\S\ref{ex: abstract Heisenberg} gives a subgroup
	$
	\Heis_n\subseteq\ThetaG(\LLL)(\kk)
	$
	with scalar subgroup $\mu_n$.
	Over an arbitrary field $\kk$, there is a difficulty
	in applying this construction to the proof of
	Theorem~\ref{thm:surface-criterion}.
	If $x\in E[n](\kk)$ and $g$ is a lift of $t_x$ to
	$\LLL$, then $g^n$ induces the identity on $E$ and
	hence acts on $\LLL$ by multiplication by some
	$c\in\kk^*$. Replacing $g$ by $\lambda g$ amounts
	to replacing $c$ by $\lambda^n c$. Thus we cannot
	always arrange that $g^n=1$, since $c$ need not
	have an $n$th root in $\kk$.
	The symmetry of $\OOO_E(n[O])$ allows us to overcome
	this difficulty by passing to its tensor square.
	
	\begin{Proposition}\label{prop:symmetric-lift}
		Let $\LLL$ be a \emph{symmetric} line bundle on an
		abelian variety $B$ over $\kk$, i.e.,
		$[-1]^*\LLL\simeq\LLL$ (where $[-1]\colon B\to B$
		denotes the inversion $x\mapsto-x$).
		Every point of finite order in $K(\LLL)(\kk)$ admits
		a lift of the same order to $\ThetaG(\LLL^{\otimes2})(\kk)$.
		
		In particular, for every finite subgroup
		$F\subseteq K(\LLL)(\kk)$, we have
		\begin{equation}\label{eq:theta-square}
			\Jord\bigl(\ThetaG(\LLL^{\otimes2})_F\bigr)
			=\sqrt{[F:\ker(e_{\LLL}^2|_F)]},
		\end{equation}
		where $\ThetaG(\LLL^{\otimes2})_F$ denotes the inverse
		image of $F$ in $\ThetaG(\LLL^{\otimes2})(\kk)$.
	\end{Proposition}
	\begin{proof}
			Choose an isomorphism
			$\psi\colon\LLL\iso[-1]^*\LLL$ over $\kk$,
			which exists by symmetry of $\LLL$.
			Since $([-1]^*\LLL)_y=\LLL_{-y}$, the isomorphisms
			$
			\psi_y\colon\LLL_y\iso\LLL_{-y}
			$
			define a lift $j$ of inversion to $\LLL$.
			Let $x\in K(\LLL)(\kk)$ have order $n$ and choose
			any lift $g$ of $t_x$ to $\LLL$. Since
			$
			[-1]\circ t_{-x}\circ[-1]=t_x
			$,
			the automorphism $g'=j\circ g^{-1}\circ j^{-1}$ of $\LLL$
			also lifts $t_x$ (cf.~\cite[p.~308]{Mumford1966}).
		Write $g^n=c\in\kk^*$. Since $j$ commutes with
		scalar multiplication, we have
		$
		(g')^n=j\circ g^{-n}\circ j^{-1}=c^{-1}.
		$
		Thus the tensor product of the two lifts
		\[
		u=g\otimes g'\in\ThetaG(\LLL^{\otimes2})(\kk)
		\]
		satisfies $u^n=1$. As $u$ maps to $x$,
		its order is exactly $n$.
		
		\medskip
		
		Finally, consider the theta-extension
		\[
		1\longrightarrow\kk^*
		\longrightarrow\ThetaG(\LLL^{\otimes2})_F
		\longrightarrow F\longrightarrow0.
		\]
		By the preceding construction, every $x\in F$ admits
		a lift $u$ of order $\ord(x)$ to this extension.
		Moreover, by multiplicativity of the commutator pairing
		under tensor products
		\cite[Proposition~8.6(ii)]{VanDerGeerMoonen}, we have
		$
		e_{\LLL^{\otimes2}}(x,y)=e_{\LLL}(x,y)^2
		$ for $x,y\in F$. 
		Since every finite subgroup of $\kk^*$ is cyclic,
		\eqref{eq:theta-square} follows from
		Theorem~\ref{thm:finite-lifts}.
	\end{proof}
	
\section{Preliminary reductions}\label{sec:reductions}

Before turning to the proofs of our main theorems, we make
a few preliminary remarks to narrow down the range of fields
and varieties that we need to consider.

\subsection{The BFS property}

Over certain fields, birational automorphism groups are
known to enjoy a property considerably stronger than the
Jordan property. A group is said to have \emph{bounded finite
subgroups} (or to enjoy the \emph{BFS property}) if the orders
of its finite subgroups are uniformly bounded
\cite[Definition~1.2]{ProkhorovShramov2014}.
The study of such bounds goes back, of course, to Minkowski's
celebrated theorem on finite subgroups of $\GL_n(\QQ)$
(see, e.g., \cite[Theorem~2.12]{ProkhorovShramov2014}).
The following result is due to Prokhorov and Shramov
\cite[Theorem~1.4]{ProkhorovShramov2014}, assuming the
Borisov--Alexeev--Borisov conjecture, subsequently proved
by Birkar \cite[Theorem~1.1]{Birkar2021}.

\begin{Theorem}\label{thm:finitely-generated-fields-bounded}
	Let $\kk$ be a finitely generated extension of $\QQ$,
	and let $X$ be a variety over $\kk$. There is a constant
	$b=b(X,\kk)$ such that every finite subgroup
	$G\subseteq\Bir(X)$ satisfies $|G|\leqslant b$.
	In particular, $\Bir(X)$ is Jordan.
\end{Theorem}

Over $\RR$, however, the BFS property may fail even for
curves. Indeed, both $\PGL_2(\RR)\simeq\Aut_\RR(\PP^1)$
and the automorphism group of any real elliptic curve $E$
contain cyclic subgroups of arbitrarily large order.
The former contains the image of the rotation group
$\SO_2(\RR)$, while the latter contains the circle
$E(\RR)^\circ$ acting by translations
\cite[Proposition~1.1]{GrossHarris}.

\subsection{Non-uniruled varieties and irregularity}

There are also purely geometric conditions on $X$ ensuring
that $\Bir(X)$ is Jordan, regardless of the ground field
of characteristic zero.
Throughout the paper, uniruledness and rational connectedness
are understood geometrically, i.e., after extension of scalars
to $\overline\kk$. Recall also that the \emph{irregularity}
of a variety $X$ is defined by
$
q(X)=\dim_\kk \Cohom^1(X',\OOO_{X'}),
$
where $X'$ is any smooth projective model of $X$.

The following theorem summarizes the three assertions of
\cite[Theorem~1.8]{ProkhorovShramov2014}, again taking into
account Birkar's proof of the Borisov--Alexeev--Borisov
conjecture.

\begin{Theorem}\label{thm:non-uniruled-Jordan}
	Let $X$ be a variety over a field of characteristic zero.
	If $X$ is non-uniruled or $q(X)=0$, then $\Bir(X)$ is
	Jordan. If both conditions hold, then $\Bir(X)$ has
	bounded finite subgroups.
\end{Theorem}

Thus, in looking for varieties with non-Jordan groups of
birational automorphisms, we may restrict our attention
to uniruled varieties of positive irregularity.

\subsection{The MRC fibration}\label{sec:mrc}

For such varieties, the maximal rationally connected
fibration allows us to study finite groups of birational
automorphisms through their actions on varieties of smaller
dimension.

\begin{Definition}\label{def:MRC}
	A \emph{maximal rationally connected fibration}, or
	\emph{MRC fibration}, of a variety $X$ is a dominant
	rational map $\pi\colon X\dashrightarrow B$ with
	rationally connected geometric generic fibre and
	non-uniruled normal projective base.
	We take the generic fibre on a smooth projective
	resolution of $\pi$.
\end{Definition}

The MRC fibration exists over $\kk$ and is unique up to
birational equivalence. Its base change to $\overline\kk$
is the MRC fibration of $X_{\overline\kk}$.
See \cite[IV.5]{Kollar1996} and
\cite[\S 6]{ProkhorovShramov2014}.
The non-uniruledness of the base follows from the
Graber--Harris--Starr theorem
\cite[Corollary~1.4]{GraberHarrisStarr2003}.
We shall always take $B$ to be smooth and projective.
Recall that
$
q(B)=q(X)
$
by \cite[Proposition~6.2(v)]{ProkhorovShramov2014}.
In particular, if $X$ is uniruled and $q(X)>0$, then
$
0<\dim B<\dim X.
$
Thus, for surfaces, the base is a curve of genus $q(X)$,
while for threefolds we must also allow a non-uniruled
surface of positive irregularity.

\medskip

By functoriality of the MRC fibration
\cite[Theorem~IV.5.5]{Kollar1996}, every $g\in\Bir(X)$
induces a birational selfmap $\rho(g)$ of $B$ such that
$
\pi\circ g=\rho(g)\circ\pi.
$
In the case of surfaces, we shall use the following
elementary consequence.

\begin{Definition}\label{def:k-ruled}
	A \emph{ruling} on a smooth projective surface $X$
	over $\kk$ is a surjective morphism $\pi\colon X\to B$
	to a smooth projective curve $B$ such that the generic
	fibre of $\pi$ is a smooth geometrically integral curve
	of genus zero. We call $X$ \emph{$\kk$-ruled} if it
	admits a ruling (cf.~\cite[\S C.4]{Reid1997}).
	We do not require the generic fibre to have
	a $\kk(B)$-point.
\end{Definition}

Every ruling over a curve of positive genus is an MRC
fibration.

\begin{Lemma}\label{lem: ruled}
	Let $X$ be a smooth projective surface over $\kk$.
	Suppose that $X_{\overline\kk}$ is birational to
	$\PP^1_{\overline\kk}\times C$, where $C$ is a smooth
	projective curve of positive genus over $\overline\kk$.
	Then $X$ admits a ruling $\pi\colon X\to B$ with
	$B_{\overline\kk}\simeq C$. Every element of $\Bir(X)$
	preserves this ruling.
\end{Lemma}
\begin{proof}
	Take the MRC fibration $\pi\colon X\dashrightarrow B$ with
	$B$ smooth and projective. Over $\overline\kk$ it is birationally
	equivalent to the projection onto $C$, so $B_{\overline\kk}\simeq C$.
	Every geometric exceptional curve in a resolution of~$\pi$
	is rational and hence maps to a point of $B_{\overline\kk}$.
	Thus $\pi$ extends to a morphism on $X$. Its generic fibre
	is a smooth projective curve of genus zero.
\end{proof}

\subsection{The standard exact sequence}\label{sec:standard-sequence}

Let $\pi\colon X\dashrightarrow B$ be a dominant rational
map, put $K=\kk(B)$, and let $F$ be a smooth projective
model of the generic fibre. Suppose that a subgroup
$G\subseteq\Bir(X)$ preserves $\pi$. We then have the
\emph{standard exact sequence}
(cf.~\cite[Proposition~6.2, (6.3)]{ProkhorovShramov2014})
\begin{equation}\label{eq: short exact}
	1\longrightarrow G_F\longrightarrow G
	\overset{\rho}{\longrightarrow}G_B\longrightarrow1,
	\qquad G_F\subseteq\Bir_K(F),\quad G_B\subseteq\Bir(B).
\end{equation}
Here $\rho$ is determined by the relation
$\pi\circ g=\rho(g)\circ\pi$. Thus $G_F=\ker\rho$ consists
of the elements acting fibrewise, and $G_B=\rho(G)$ is
the group induced on the base.

In particular, for the MRC fibration we may take
$G=\Bir(X)$. The resulting homomorphism
$\Bir(X)\to\Bir(B)$ need not be surjective.
For instance, in the case of a conic bundle, every
birational selfmap of $B$ that lifts to $X$ must preserve
the Brauer class of the generic fibre
(see the example concerning condition~\textup{(ii)}
in \S\ref{rem: real classification conditions}).
	
	\subsection{The normalizer lemma}
	
	The following version of Serre's normalizer lemma
	\cite[Lemma~5.2]{Serre2009} applies to forms of projective space.
	For conics, see also \cite[Lemma~3.1]{Yasinsky2017} and
	\cite[Lemma~3.1]{Zaitsev}.
	
	\begin{Lemma}\label{lem: main lemma surface}
		In the setting of \eqref{eq: short exact}, suppose that
		$G$ acts on $F$ by semilinear automorphisms and that
		$F_{\overline K}\simeq\PP^n_{\overline K}$.
		If $g\in G$ normalizes $\langle h\rangle$ for some
		$h\in G_F$, then $g^\ell$ commutes with $h$ for some
		\[
		\ell\in\{\ord(\tau)\mid \tau\in\mathfrak S_{n+1}\}.
		\]
		In particular, $g^{\lcm(1,\ldots,n+1)}$ commutes with $h$.
		If $n=1$, then $ghg^{-1}=h$ or $h^{-1}$.
	\end{Lemma}
	\begin{proof}
		If $h$ has infinite order, then $ghg^{-1}=h^{\pm1}$,
		so we may take $\ell=2$. We may thus assume that $h$
		has finite order.
		The action of $g$ on the generic fibre induces
		the $\kk$-automorphism $(\rho(g)^{-1})^*$ of $\kk(B)$.
		It extends to $\overline\kk(B_{\overline\kk})$ by acting
		trivially on $\overline\kk$. Extend this automorphism further
		to an algebraic closure $\Omega$ of this field and denote
		the resulting automorphism by $\sigma$.
		By construction, $\sigma$ fixes $\overline\kk$ pointwise,
		and therefore fixes every root of unity.
		
		Write $m=\ord(h)$ and $ghg^{-1}=h^a$, where $\gcd(a,m)=1$.
		Identify $F_\Omega$ with $\PP^n_\Omega$, and choose
		a matrix $A\in\GL_{n+1}(\Omega)$ representing $h$.
		Since $A^m=cI$ for some $c\in\Omega^*$ and
		$\charact(\kk)=0$, the matrix $A$ is diagonalizable over $\Omega$.
		If $\lambda_0,\ldots,\lambda_n$ are its eigenvalues, then
		$\lambda_i^m=c$ for every $i$, and hence
		$(\lambda_i/\lambda_0)^m=1$.
		After choosing an eigenbasis and multiplying $A$ by
		$\lambda_0^{-1}$, we get
		\[
		h=[D],\qquad
		D=\diag(\zeta_0,\ldots,\zeta_n),\qquad
		\zeta_0=1,\quad \zeta_i\in\mu_m(\overline\kk).
		\]
		In particular, $\sigma(D)=D$.
		
		\medskip
		
		Let $\widetilde g$ denote the $\sigma$-semilinear automorphism
		of $\PP^n_\Omega$ induced by $g$. Consider the
		coordinatewise $\sigma$-semilinear automorphism
		\[
		s_\sigma\colon\PP^n_\Omega\to\PP^n_\Omega,
		\qquad
		[x_0:\cdots:x_n]\mapsto
		[\sigma(x_0):\cdots:\sigma(x_n)].
		\]
		Its inverse is $s_{\sigma^{-1}}$.
		The automorphisms $\widetilde g$ and $s_\sigma$ induce
		the same automorphism of the base $\Spec\Omega$.
		Thus $u=\widetilde g\circ s_{\sigma^{-1}}$ induces the
		identity on $\Spec\Omega$, and hence is an
		$\Omega$-automorphism of $\PP^n_\Omega$.
		Therefore, there exists $M\in\GL_{n+1}(\Omega)$ such that
		$u([v])=[Mv]$, and
		\[
		\widetilde g([v])=[M\sigma(v)].
		\]
		For any matrix $D\in\GL_{n+1}(\Omega)$ satisfying
		$\sigma(D)=D$, we have
		\[
		(M\sigma)D(M\sigma)^{-1}
		=M\sigma(D)M^{-1}
		=MDM^{-1}.
		\]
		For $D=\diag(\zeta_0,\ldots,\zeta_n)$, the relation
		$ghg^{-1}=h^a$ therefore yields
		\[
		[MDM^{-1}]=[D^a].
		\]
		Comparing eigenvalues, we see that there exist
		$\tau\in\mathfrak S_{n+1}$ and $c\in\Omega^*$ such that
		\[
		\zeta_i^a=c\zeta_{\tau(i)}
		\qquad(0\leq i\leq n).
		\]
		Dividing the equalities for $i$ and $j$ and iterating,
		for $\ell=\ord(\tau)$ we obtain
		\[
		\left(\frac{\zeta_i}{\zeta_j}\right)^{a^\ell}
		=\frac{\zeta_{\tau^\ell(i)}}{\zeta_{\tau^\ell(j)}}
		=\frac{\zeta_i}{\zeta_j}.
		\]
		Thus $D^{a^\ell-1}$ is scalar, and
		$g^\ell h g^{-\ell}=h^{a^\ell}=h$.
		If $n=1$, put $r=\zeta_0/\zeta_1$.
		Since $\tau\in\mathfrak S_2$, the same relation gives
		$r^a=r$ or $r^a=r^{-1}$.
		The element $r$ has order $m$, so $a\equiv\pm1\pmod m$,	and hence $ghg^{-1}=h$ or $h^{-1}$.
	\end{proof}
	
	\begin{Corollary}\label{cor:conic-cyclic-base}
		In the setting of \eqref{eq: short exact}, suppose that
		$G$ is finite, $F$ is a smooth conic and
		$G_B$ contains a cyclic subgroup of index $m$. Then $G$
		contains an abelian subgroup of index at most $12m$.
	\end{Corollary}
	\begin{proof}
		Passing to the inverse image of the given cyclic subgroup,
		which has index $m$ in $G$, we may assume that $G_B$ is cyclic.
		Then it suffices to find an abelian subgroup of $G$ of index at most $12$. Let $\gamma$ be a generator of $G_B$ and choose a lift
		$g_0\in G$ of $\gamma$. If $|G_F|\leq12$, then
		$
		[G:\langle g_0\rangle]\leq12.
		$
		If $G_F$ is cyclic, Lemma~\ref{lem: main lemma surface}
		shows that $g_0^2$ centralizes $G_F$. Hence
		$\langle G_F,g_0^2\rangle$ is abelian of index at most two
		in $G$.
		
		\medskip
		
		By Klein's classification,
		the remaining possibilities for $G_F$ are a dihedral group,
		$\mathfrak S_4$ and $\mathfrak A_5$. Let $C\subseteq G_F$
		be the rotation subgroup, a Sylow $3$-subgroup and a Sylow
		$5$-subgroup, respectively. In each case $C$ is cyclic and
		$[G_F:C]\leq12$.
		
		\medskip
		
		Now the standard Frattini-type argument  shows that $\gamma$ admits a lift normalizing $C$.
		Indeed, since $G_F$ is normal in $G$, conjugation by $g_0$
		induces an automorphism of $G_F$. In the dihedral case
		the rotation subgroup is characteristic, while in the
		other two cases Sylow's theorem implies that $g_0Cg_0^{-1}$
		is conjugate to $C$ in $G_F$. Thus in all three cases
		there exists $u\in G_F$ such that
		$
		g_0Cg_0^{-1}=uCu^{-1}.
		$
		Consequently, $g_1=u^{-1}g_0$ normalizes $C$ and still
		satisfies $\rho(g_1)=\gamma$. 
		
		\medskip
		
		By Lemma~\ref{lem: main lemma surface}, conjugation by $g_1$
		acts on $C$ either trivially or by inversion.
		In the first case put $v=1$. In the second case choose
		$v\in G_F$ inducing inversion on $C$. We may take
		a reflection, a transposition or a double transposition,
		respectively.
		Then $g_2=v^{-1}g_1$ centralizes $C$ and
		$\rho(g_2)=\gamma$.
		Thus $A=\langle C,g_2\rangle$ is abelian.
		Since $\rho(A)=G_B$, we have $G=G_FA$, and hence
		\[
		[G:A]=[G_F:G_F\cap A]\leq[G_F:C]\leq12.
		\]
	\end{proof}
	
	\subsection{Fields of positive characteristic}\label{sec:positive-characteristic}
	
	For comparison with Theorem~\ref{thm:surface-criterion},
	we briefly consider the same question in positive
	characteristic. In this case, the answer depends only
	on whether the ground field is finite.
	The following lemma extends the construction of
	Zaitsev \cite[Lemma~4.1]{Zaitsev2026} from the rational
	function field $\mathfield{F}_q(t)$ to arbitrary infinite
	fields of positive characteristic.
	
	\begin{Lemma}\label{lem:positive-characteristic}
		Let $\FF$ be an infinite field of characteristic $p>0$.
		Then $\PGL_3(\FF)$ contains finite $p$-subgroups in which
		the least index of an abelian subgroup is arbitrarily large.
	\end{Lemma}
	\begin{proof}
		Let $V\subseteq\FF$ be a finite-dimensional vector space
		over $\mathfield{F}_p$, and let $W$ be the
		$\mathfield{F}_p$-linear span of the products $ab$
		with $a,b\in V$. Clearly, $W$ is finite-dimensional,
		since it is spanned by the pairwise products of the
		elements of a basis of $V$.
		Consider the matrices
		\[
		g(a,b,c)=
		\begin{pmatrix}
			1&a&c\\
			0&1&b\\
			0&0&1
		\end{pmatrix},
		\qquad a,b\in V,\quad c\in W.
		\]
		These matrices form a group
		$G$ of order
		$
		|G|=|V|^2|W|=p^{2\dim V+\dim W}.
		$
		Since the only scalar matrix in $G$ is the identity,
		we may regard $G$ as a finite $p$-subgroup of
		$\PGL_3(\FF)$.
		
		\medskip
		
		Consider the surjective homomorphism
		\[
		\rho\colon G\longrightarrow V\times V,
		\qquad g(a,b,c)\longmapsto(a,b).
		\]
	 	Two elements
		$g(a,b,c)$ and $g(a',b',c')$ commute if and only if
		$ab'=a'b$, i.e., if and only if the vectors $(a,b)$
		and $(a',b')$ are linearly dependent over $\FF$.
		Let $H\subseteq G$ be an abelian subgroup.
		If $\rho(H)\ne0$, choose a nonzero vector
		$(a,b)\in\rho(H)$. Every element of $\rho(H)$ is
		then proportional to $(a,b)$ over $\FF$, so
		$\rho(H)$ lies on the line $\FF(a,b)\subseteq\FF^2$.
		At least one of the two coordinate projections is
		injective on this line, hence $|\rho(H)|\leqslant|V|$, and this
		bound holds trivially also when $\rho(H)=0$.
		Therefore,
		\[
		[G:H]\geqslant[V\times V:\rho(H)]\geqslant|V|.
		\]
		Since $\FF$ is infinite, we may take $V$ of arbitrarily
		large dimension over $\mathfield{F}_p$.
	\end{proof}
	
	\begin{proof}[Proof of Corollary~\ref{cor:positive-characteristic}]
		Clearly \textup{(i)} implies \textup{(ii)}.
		By Lemma~\ref{lem:positive-characteristic}, \textup{(ii)}
		implies \textup{(iii)} since $\Bir_\kk(\PP^2)$ contains
		$\PGL_3(\kk)$.
		Finally, \textup{(iii)} implies \textup{(i)} by
		\cite[Theorem~1.1]{Zaitsev2026}.
	\end{proof}
	
	\section{The Jordan property for surfaces}
	\label{sec:surfaces}\label{sec:surface-proof}
	
	Before proving our first main theorem, let us recall what the
	Weil pairing is. Let $E$ be an elliptic curve over $\kk$ and
	let $n\geq 2$. The group $E[n](\overline\kk)$ is a free
	$\ZZ/n\ZZ$-module of rank two \cite[Corollary~III.6.4]{Silverman}.
	The \emph{Weil pairing}
	\[
	e_n\colon E[n](\overline\kk)\times E[n](\overline\kk)\to\mu_n
	\]
	is a canonical non-degenerate alternating bilinear pairing.
	It is Galois equivariant \cite[Proposition~III.8.1]{Silverman}.
	Thus for every $\sigma\in\Gamma_\kk$ we have
	\[
	e_n(\sigma P,\sigma Q)=\sigma(e_n(P,Q)).
	\]
	If $P,Q$ form a basis, then $e_n(P,Q)$ is a primitive $n$th root of unity. Thus $n\in\TorsionSet_\kk(E)$ implies $\mu_n\subseteq\kk^*$
	\cite[Corollary~III.8.1.1]{Silverman}.
	Put
	\[
	b_\kk(E)=\sup\TorsionSet_\kk(E),\qquad w=|\mu(\kk)|,
	\]
	allowing either quantity to be infinite. The field $\kk$ is
	$\TorsionSet$-finite precisely when $b_\kk(E)$ is finite for
	every elliptic curve $E$ over $\kk$. If $w$ is finite, then
	every $n\in\TorsionSet_\kk(E)$ divides $w$, so $b_\kk(E)\leq w$.
	
	\begin{Lemma}\label{lem: genus one cyclic}
		Every finite subgroup of $E(\kk)$ contains a cyclic subgroup
		of index $a$ for some $a\in\TorsionSet_\kk(E)$.
		If $B$ is a smooth projective curve of genus one with Jacobian
		$E$, then every finite subgroup of $\Aut_\kk(B)$ contains a
		cyclic subgroup of index at most $db_\kk(E)$, where
		$d=|\Aut_\kk(E,0)|\leqslant6$.
	\end{Lemma}
	\begin{proof}
		Let $T\subseteq E(\kk)$ be a finite subgroup of exponent $N$.
		Since $T\subseteq E[N](\overline\kk)$, we have
		\[
		T\simeq\ZZ/a\ZZ\times\ZZ/N\ZZ,\qquad a\mid N.
		\]
		Thus $|T[a]|=a^2$, so $T[a]=E[a](\overline\kk)$ and
		$a\in\TorsionSet_\kk(E)$. The second factor has index $a$.
		For the case of finitely many roots of unity, see also
		\cite[Corollary~12.3]{Stoll2023}.
		Recall that $B$ is a torsor under its Jacobian~$E$, see
		\cite[Theorem~X.3.8 and Exercise~10.3]{Silverman}.
		The action of $\Aut_\kk(B)$ on the Jacobian gives
		an exact sequence
		\[
		1\longrightarrow E(\kk)\longrightarrow\Aut_\kk(B)
		\longrightarrow\Aut_\kk(E,0),
		\]
		where the first map sends $a$ to the translation $t_a$.
		Indeed, the induced action on the Jacobian sends the
		divisor class $P-Q$ to $g(P)-g(Q)$ for
		$P,Q\in B(\overline\kk)$. Thus $g$ lies in the kernel
		precisely when $g(P)-P$ is constant, i.e., when $g$ is
		a translation $t_a$ for some $a\in E(\overline\kk)$
		(cf.~\cite[Proposition~X.5.1]{Silverman}).
		Since $B$ is an $E$-torsor over $\kk$, we have
		$\sigma t_a\sigma^{-1}=t_{\sigma(a)}$ for every
		$\sigma\in\Gamma_\kk$. Hence $t_a$ is defined over $\kk$
		if and only if $a\in E(\kk)$.
		
		Now let $G\subseteq\Aut_\kk(B)$ be finite.
		By the exact sequence above, the subgroup
		$T=G\cap E(\kk)$ has index at most
		$d=|\Aut_\kk(E,0)|\leqslant6$
		\cite[Theorem~III.10.1]{Silverman}.
		By the first assertion, $T$ contains a cyclic subgroup
		$C$ such that
		\[
		[G:C]=[G:T][T:C]\leqslant db_\kk(E).
		\]
	\end{proof}
	
	\begin{Theorem}\label{thm: jordan surfaces}
		Let $\pi\colon X\to B$ be a ruling over a curve of genus one
		and put $E=\Jac(B)$. If $\TorsionSet_\kk(E)$ is finite, then
		$\Bir(X)$ is Jordan. More precisely, every finite subgroup
		$G\subseteq\Bir(X)$ contains an abelian subgroup $A$ with
		\begin{equation}\label{eq: abelian index}
			[G:A]\leq12db_\kk(E)\leq72b_\kk(E),
			\qquad d=|\Aut_\kk(E,0)|.
		\end{equation}
		In particular, if $w$ is finite, the hypothesis holds and
		$[G:A]\leq 72w$.
		
		For $X=E\times\PP^1$, finiteness of $\TorsionSet_\kk(E)$ is also necessary for $\Bir_\kk(X)$ to be Jordan.
	\end{Theorem}
	\begin{proof}
		By \S\ref{sec:mrc}, the ruling $\pi$ is the MRC fibration of $X$. In \eqref{eq: short exact} the generic fibre is a smooth conic and $G_B\subseteq\Aut_\kk(B)$. Lemma~\ref{lem: genus one cyclic} and Corollary~\ref{cor:conic-cyclic-base} give
		\eqref{eq: abelian index}. 
		
		Now let $X=E\times\PP^1$ and take $n\in\TorsionSet_\kk(E)$
		with $n\geq 2$. Put $F=E[n](\kk)$ and $\LLL=\OOO_E(n[0])$.
		By~\S\ref{ex: Mumford theta}, the pairing $e_{\LLL}$
		is non-degenerate on $F$. Since
		$e_{\LLL}(x,y)^2=e_{\LLL}(2x,y)$, we have
		$\ker(e_{\LLL}^2|_F)=F[2]$. Since $\LLL$ is symmetric,
		\eqref{eq:theta-square} and the embedding of the theta group
		into $\Bir(X)$ give
		\[
		\Jord\bigl(\Bir(X)\bigr)
		\geqslant\Jord\bigl(\ThetaG(\LLL^{\otimes2})_F\bigr)
		=\sqrt{[F:F[2]]}\geq \frac{n}{2}.
		\]
		Thus $\TorsionSet_\kk(E)$ is finite whenever $\Bir(X)$ is Jordan.
	\end{proof}
	
	\begin{proof}[Proof of Theorem~\ref{thm:surface-criterion}]
		Clearly \textup{(i)} implies \textup{(ii)}. By
		Theorem~\ref{thm: jordan surfaces}, \textup{(ii)} implies \textup{(iii)}.
		Now suppose that $\kk$ is $\TorsionSet$-finite. To prove
		\textup{(i)}, we may assume that $X$ is smooth and projective.
		If $\Bir(X)$ is not Jordan, neither is $\Bir(X_{\overline\kk})$.
		By \cite[Theorem~2.32]{Popov2011}, $X_{\overline\kk}$ is then
		birational to the product of an elliptic curve with $\PP^1$.
		Lemma~\ref{lem: ruled} gives a ruling $X\to B$ over a curve of
		genus one. Since $\TorsionSet_\kk(\Jac(B))$ is finite, this
		contradicts Theorem~\ref{thm: jordan surfaces}.
	\end{proof}
	
	For example, over $\RR$ we have
	$\Aut_\RR(E,0)=\{1,[-1]\}$ by
	\cite[Corollary~III.10.2]{Silverman}.
	Thus $d=2$, and \eqref{eq: abelian index} gives the
	bound $24$ if $E(\RR)$ is connected and $48$ if it
	has two connected components. In particular, if
	$B(\RR)=\varnothing$, then $E(\RR)$ necessarily has
	two connected components
	\cite[Proposition~3.3(2)]{GrossHarris}.
	
	\section{Threefolds over $\TorsionSet$-finite fields}\label{sec:threefolds}
	
	Throughout this section, we assume that $\kk$ is
	$\TorsionSet$-finite. 
	
	\subsection{Semilinear representations} To treat the case of a one-dimensional MRC
	base, we use the following variant of Guld's argument
	in the proof of \cite[Theorem~41]{Guld2020}.
	
	\begin{Lemma}\label{lem: semilinear Jordan}
		Let $\LL/\kk$ be a regular field extension and let $V$ be
		an $\LL$-vector space of dimension $d\geq 1$. Let $H$ be
		a finite group acting faithfully on $V$ by semilinear
		transformations, with associated homomorphism
		\[
		\alpha\colon H\longrightarrow\Aut_\kk(\LL),
		\qquad h\longmapsto\sigma_h,
		\qquad
		h(\lambda v)=\sigma_h(\lambda)h(v)
		\quad(\lambda\in\LL,\ v\in V).
		\]
		If $\alpha(H)$ contains a cyclic subgroup of index at most
		$m$, then $H$ contains an abelian subgroup of index at most
		$m\,d!\,\Jord_{d,\LL}^2$, where $\Jord_{d,\LL}$ is the Jordan
		constant of $\GL_d(\LL)$. In particular, this index is bounded
		in terms of $d$ and $m$ alone.
	\end{Lemma}
	
	\begin{proof}
		Put $U=\ker\alpha\subseteq\GL_\LL(V)$. By Jordan's
		theorem and the Chermak--Delgado theorem
		\cite[Theorem~1.41]{Isaacs2008}, $U$ contains a
		characteristic abelian subgroup $A$ of index at most
		$\Jord_{d,\LL}^2$. In particular, $A$ is normal in $H$.
		Choose $g\in H$ such that $\langle\alpha(g)\rangle$
		has index at most $m$ in $\alpha(H)$ and put
		$H_0=\langle A,g\rangle$. Then $H_0/A$ is cyclic and
		\[
		[H:H_0]=[\alpha(H):\alpha(H_0)]\,[U:U\cap H_0]
		\leqslant m[U:A].
		\]
		
		\medskip
		
		Since $\LL/\kk$ is regular, $\LL$ and $\overline\kk$
		are linearly disjoint over $\kk$. Thus the action of $H_0$
		extends to $V_\Omega=V\otimes_\LL\Omega$, where
		$\Omega=\LL\overline\kk$, by letting $H_0$ act trivially
		on $\overline\kk$. Since $\Omega$ contains all roots of
		unity, we have the following decomposition into common
		eigenspaces of $A$
		\[
		V_\Omega=\bigoplus_{i=1}^{s}V_{\chi_i},\qquad s\leq d.
		\]
		Since $A$ is normal in $H_0$, the group $H_0$ permutes
		these eigenspaces. The kernel $B$ of this permutation
		action centralizes $A$, since the characters $\chi_i$
		take values in $\overline\kk^*$. Thus $B$ is abelian,
		as $A\subseteq B$ and $B/A$ is cyclic. Finally,
		\[
		[H:B]\leqslant m[U:A]\,s!\leqslant m\,d!\,\Jord_{d,\LL}^2.
		\]
	\end{proof}
	
	\begin{Lemma}\label{lem: finite group semilinear}
		Let $G$ be a finite group.
		\begin{enumerate}
			\item Suppose that $G$ acts semilinearly on a nonzero
			vector space $V$ over a field $\LL$. Then every element
			of the kernel of this action fixes $\LL$ pointwise.
			
			\item Suppose that $G$ acts faithfully and semilinearly
			on a smooth variety $X$ of positive dimension over a
			field $\LL$ of characteristic zero and fixes a closed
			point $x\in X$. Then the induced semilinear action of
			$G$ on the $\kappa(x)$-vector space $T_xX$ is faithful.
		\end{enumerate}
	\end{Lemma}
	\begin{proof}
		For \textup{(i)}, let $g$ belong to the kernel and let
		$\sigma_g$ be the associated automorphism of $\LL$.
		For any nonzero $v\in V$ and any $\lambda\in \LL$ we have
		$
		\lambda v=g(\lambda v)=\sigma_g(\lambda)v
		$,
		so $\sigma_g=\mathrm{id}$.
		
		For \textup{(ii)}, the action on the local ring $\OOO_{X,x}$
		induces a semilinear action on $\mathfrak m_x/\mathfrak m_x^2$
		and hence on its dual $T_xX$. By \textup{(i)}, any element
		$g$ acting trivially on $T_xX$ fixes $\kappa(x)$ pointwise
		and is therefore an $\LL$-automorphism of $X$.
		Thus $g$ fixes every geometric point $\overline x$ above $x$
		and acts trivially on
		\[
		T_{\overline x}X_{\overline\LL}
		\simeq T_xX\otimes_{\kappa(x)}\overline\LL.
		\]
		Hence $g=1$ by \cite[Lemma~4]{Popov2014}.
	\end{proof}
	
	\subsection{Proof of Theorem \ref{thm:threefold-reduction}}
	
	We start with the case of a one-dimensional base.
	
	\begin{Proposition}\label{prop: elliptic MRC Jordan}
		Let $X$ be a threefold over $\kk$ whose maximal rationally
		connected fibration has a one-dimensional base.
		Then $\Bir_\kk(X)$ is Jordan.
	\end{Proposition}
	
	\begin{proof}
		Let $\pi\colon X\dashrightarrow B$ be the MRC fibration
		with smooth projective base and put $\LL=\kk(B)$.
		For a finite subgroup $G\subseteq\Bir(X)$, consider
		the standard exact sequence \eqref{eq: short exact}
		\[
		1\longrightarrow G_F\longrightarrow G
		\xrightarrow{\ \rho\ }G_B\longrightarrow1.
		\]
		Since $B$ is non-uniruled, it has positive genus.
		If $g(B)\geq2$, then $\Aut_\kk(B)$ is finite.
		If $g(B)=1$, we use Lemma~\ref{lem: genus one cyclic}
		and the fact that $\kk$ is $\TorsionSet$-finite.
		In either case $G_B\subseteq\Aut_\kk(B)$ contains a cyclic
		subgroup of bounded index. Passing to its inverse image
		under $\rho$, we may assume that $G_B$ is cyclic.
		
		\medskip
		
		After regularizing the action and resolving $\pi$
		equivariantly as in \cite[Lemma~12]{Guld2020}, we run
		the $G$-equivariant minimal model program over $B$
		\cite[Theorem~3]{Avilov2014}.
		Since the geometric generic fibre is a rational surface,
		the program terminates with a $G$-Mori fibre space
		$\varphi\colon X'\to Y$. We thus obtain the following
		$G$-equivariant commutative diagram
		
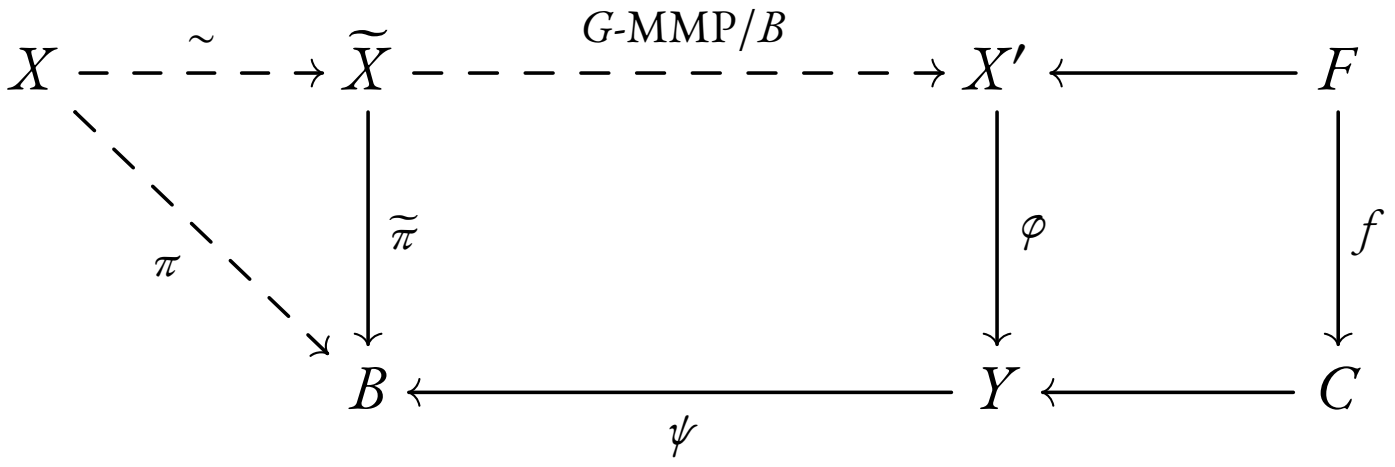
\[
		\xymatrix@C=3.8em@R=3.5em{
			X \ar@{-->}[r]^{\sim} \ar@{-->}[dr]_{\pi}
			& \widetilde X
			\ar[d]^{\widetilde\pi}
			\ar@{-->}[rr]^{G\text{-MMP}/B}
			&& X' \ar[d]^{\varphi}
			& F \ar[l] \ar[d]^{f}
			\\
			& B && Y \ar[ll]^{\psi}
			& C \ar[l]
		}
		\]
		where $\widetilde X$ is a smooth projective regularization
		of the $G$-action on $X$ and the rightmost square is
		obtained by base change to the generic point
		$\eta=\Spec\LL$ of $B$. Thus
		\[
		F=X'\times_B\eta,\qquad
		C=Y\times_B\eta,\qquad
		f=\varphi|_F.
		\]
		Since $X'$ has only isolated singularities, $F$ is smooth.
		For $g\in G$, let $g_Y$ and $g_B$ denote the induced
		automorphisms of $Y$ and $B$. The restrictions $g_F$ and
		$g_C$ to the generic fibres are semilinear with respect
		to the same automorphism of $\LL$, induced by $g_B$.
		By equivariance of $\varphi$, we have $f\circ g_F=g_C\circ f$.
		The action on $F$ is faithful since $\LL(F)=\kk(X)$.
		
		\medskip
		
		If $\dim Y=1$, then $\psi$ is an isomorphism and $F$
		is a del Pezzo surface. Since $-3K_F$ is very ample,
		its canonical linearization gives a faithful semilinear
		representation of $G$ on $\Cohom^0(F,-3K_F)$, a space of bounded dimension.
		As $\LL/\kk$ is regular and $G_B$ is cyclic,
		we conclude by Lemma~\ref{lem: semilinear Jordan}.
		
		\medskip
		
		Suppose that $\dim Y=2$. Since $Y$ is normal and $\psi$
		is projective, $C$ is a normal projective curve over~$\LL$,
		hence smooth in characteristic zero. It has genus zero
		since it is dominated by the geometrically rational surface $F$.
		The morphism $f\colon F\to C$ is a conic bundle.
		Let $G'\subseteq\Aut_\kk(Y)$ be the image of
		$\tau\colon G\to\Aut_\kk(Y)$, $g\mapsto g_Y$.
		Recall that for every $g\in G$ we have
		$
		\psi\circ g_Y=g_B\circ\psi.
		$
		Since $\psi$ is surjective, $g_Y$ uniquely determines
		$g_B$. Thus we have a surjective homomorphism
		\[
		\rho_Y\colon G'\longrightarrow G_B,
		\qquad g_Y\longmapsto g_B.
		\]
		Restricting to the generic fibre of $\psi$, we identify
		$G'$ with the group of semilinear automorphisms of~$C$
		induced by $G$. Indeed, under the identification
		$\LL(C)=\kk(Y)$ we have
		$
		g_C^*=g_Y^*$ and $ g_C^*|_{\LL}=g_B^*
		$.
		In particular, $g_C$ is an $\LL$-automorphism if and
		only if $g_B=1$. Since $G_F$ consists precisely of
		the elements of $G$ acting trivially on $B$, the
		standard exact sequence for $\psi$ takes the form
		\[
		1\longrightarrow H\longrightarrow G'
		\xrightarrow{\ \rho_Y\ }G_B\longrightarrow1,
		\qquad H=\tau(G_F)\subseteq\Aut_\LL(C).
		\]
		Since $C$ is a conic over $\LL$ and $G_B$ is cyclic,
		Corollary~\ref{cor:conic-cyclic-base} applied to $\psi$
		gives an abelian subgroup $G'_0\subseteq G'$ of bounded
		index. As
		$
		[G:\tau^{-1}(G'_0)]=[G':G'_0],
		$
		we may replace $G$ by $\tau^{-1}(G'_0)$ and assume
		that $G'$ is abelian, retaining the same notation.
		
		\medskip
		
		If $H=1$, then $G'\simeq G_B$ is cyclic.
		Since the generic fibre of $\varphi$ is a smooth conic,
		the assertion follows by applying
		Corollary~\ref{cor:conic-cyclic-base} to $\varphi$.
		Suppose that $H\ne1$ and choose a nontrivial element
		$h\in H$. Since $h$ is an $\LL$-automorphism of the
		conic $C$ of finite order, it has exactly two fixed
		points over $\overline\LL$. Their sum is a divisor
		of degree two on $C$ defined over $\LL$.
		Since every element of $G'$ commutes with $h$,
		it preserves this divisor. Thus, for any closed
		point $p$ in its support, we have
		\[
		[\kappa(p):\LL]\leq 2,\qquad
		[G:G_p]\leq 2.
		\]
		Replacing $G$ by the stabilizer $G_p$, we may assume
		that $G$ preserves the fibre $F_p=f^{-1}(p)$.
		
		\medskip
		
		Suppose first that $F_p$ is singular. Geometrically, it
		consists of two lines meeting transversally at a point $x$.
		Since $x$ is the unique singular point of $F_p$, it is
		fixed by $G$ and $\kappa(x)=\kappa(p)$.
		By Lemma~\ref{lem: finite group semilinear}\textup{(ii)}, the semilinear
		action of $G$ on $T_xF$ is faithful.
		
		\medskip
		
		Suppose now that $F_p$ is smooth. Consider the natural
		semilinear action of $G$ on the $\kappa(p)$-vector space
		\[
		V=T_pC\oplus\Cohom^0(F_p,-K_{F_p}).
		\]
		Let $g$ belong to the kernel of this action.
		By Lemma~\ref{lem: finite group semilinear}\textup{(i)}, $g$ fixes
		$\kappa(p)$ pointwise. Since $-K_{F_p}$ is very ample,
		$g$ acts trivially on $F_p$.
		Choose any closed point $x\in F_p$. Then $g$ fixes $x$
		and acts trivially on $\kappa(x)$. Since $f$ is smooth
		at $x$, we have a $g$-equivariant exact sequence
		\[
		0\longrightarrow T_xF_p\longrightarrow T_xF
		\longrightarrow T_pC\otimes_{\kappa(p)}\kappa(x)
		\longrightarrow0.
		\]
		Since $g$ acts trivially on both the subspace and the
		quotient, it acts trivially on $T_xF$ by complete
		reducibility. Applying Lemma~\ref{lem: finite group semilinear}\textup{(ii)}
		to $\langle g\rangle$, we obtain $g=1$.
		
		\medskip
		
		In either case, restriction of scalars from $\kappa(p)$
		to $\LL$ gives a faithful semilinear representation of $G$
		of bounded dimension, since $[\kappa(p):\LL]\leq 2$.
		The extension $\LL/\kk$ is regular and the image of $G$
		in $\Aut_\kk(\LL)$ is cyclic. Thus
		Lemma~\ref{lem: semilinear Jordan} completes the proof.
	\end{proof}
	
	\begin{Proposition}\label{prop:threefold-nonabelian-mrc-base}
		Let $X$ be a threefold over $\kk$ whose MRC base is
		a surface. If $\Bir(X)$ is not Jordan, the smooth
		projective geometrically minimal model $S$ of the base
		is a torsor under the abelian surface $\Aut^\circ_\kk(S)$.
	\end{Proposition}
	
	\begin{proof}
		The smooth minimal model of the geometric base is unique
		since the base is non-uniruled. It therefore descends
		to a smooth projective surface $S$ over $\kk$.
		We have $\Bir(S)=\Aut(S)$, and $A=\Aut^\circ_\kk(S)$
		is an abelian variety by \cite[Proposition~7.1.4]{Brion2017}.
		Since $A$ acts faithfully, its geometric stabilizers are
		affine by \cite[Proposition~3.1.6]{Brion2017}, hence finite
		by properness. Thus every geometric orbit is closed and
		has dimension $\dim A$, so $\dim A\leq 2$.
		
		\medskip
		
		Suppose that $\Bir(X)$ is not Jordan.
		Let $G\subseteq\Bir(X)$ be finite and put $B=S$ in
		\eqref{eq: short exact}. By \cite[Lemma~2.5]{MengZhang2018},
		applied to $S_{\overline\kk}$, the index
		\[
		[G_B:G_B\cap A(\kk)]=[G_B:G_B\cap A(\overline\kk)]
		\]
		is bounded independently of $G$. If $\dim A=0$, this
		bounds the order of $G_B$. If $\dim A=1$, then $A$ is
		an elliptic curve over $\kk$. Since $\kk$ is
		$\TorsionSet$-finite, Lemma~\ref{lem: genus one cyclic}
		gives a cyclic subgroup of bounded index in $G_B\cap A(\kk)$.
		In either case Corollary~\ref{cor:conic-cyclic-base} would
		imply that $\Bir(X)$ is Jordan.
		
		Thus $\dim A=2$ and the action is geometrically transitive.
		Since $A$ is commutative, each geometric stabilizer fixes
		the entire orbit, hence is trivial by faithfulness.
		It follows that $S$ is an $A$-torsor.
	\end{proof}
	
	\begin{proof}[Proof of Theorem~\ref{thm:threefold-reduction}]
		Suppose that $\Bir(X)$ is not Jordan. Then
		$\Bir(X_{\overline\kk})$ is not Jordan either. By
		Theorem~\ref{thm: PS threefolds} and the uniqueness of the
		MRC fibration (\S\ref{sec:mrc}), the MRC base has dimension
		one or two. Proposition~\ref{prop: elliptic MRC Jordan}
		excludes the first case. By
		Proposition~\ref{prop:threefold-nonabelian-mrc-base}, the smooth
		projective geometrically minimal model $S$ of the base
		is a torsor under an abelian surface.
		The smooth projective model of the generic fibre
		is a conic over $\kk(S)$. It splits over
		$\overline\kk(S_{\overline\kk})$, since the geometric MRC
		fibration is birationally equivalent to the projection
		$S_{\overline\kk}\times\PP^1\to S_{\overline\kk}$.
		
		\medskip
		
		For the example over $\RR$, let $E$ be a complex elliptic
		curve and put $A=\Res_{\CC/\RR}E$. For odd $n\geq 3$,
		consider the action of $\Heis_n$ on $\LLL=\OOO_E(n[O])$
		as in \S\ref{ex: Mumford theta}. The induced action on
		$E$ is by translations, with kernel $\mu_n$.
		Applying Weil restriction to the total space of $\LLL$,
		we obtain an action of $\Heis_n$ on a vector bundle
		$\mathcal V$ of rank two over $A$. Indeed, over
		$A_{\CC}=E\times\overline E$ we have
		\[
		\mathcal V_{\CC}\simeq
		\operatorname{pr}_1^*\LLL\oplus
		\operatorname{pr}_2^*\overline{\LLL},
		\]
		with each $g\in\Heis_n$ acting by $(g,\overline g)$.
		In particular, the kernel of the action on $A$ is still
		$\mu_n$, and $\zeta\in\mu_n$ acts on the two summands
		by $\zeta$ and $\zeta^{-1}$, respectively.
		Since $n$ is odd, $\zeta=\zeta^{-1}$ only for $\zeta=1$.
		Thus the induced action on $\PP_A(\mathcal V)$ is faithful.
		A rational trivialization of $\mathcal V$ gives an embedding
		$
		\Heis_n\hookrightarrow\Bir_{\RR}(A\times\PP^1_{\RR})
		$, and the result follows.
	\end{proof}
	
	\section{The Jordan property for real threefolds}\label{sec:real}
	
	\subsection{Degenerate fibres of conic bundles}\label{sec:degenerate-fibres}
	
	Let $\pi\colon X\to S$ be a real conic bundle. Here $X$ and
	$S$ are smooth and projective, and the generic fibre $F$ is
	a smooth conic over $\LL=\RR(S)$. We do not assume that $\pi$
	is flat. Throughout this section, we identify reduced Weil
	divisors with their supports.
	
	For a prime divisor $B$ on $S$, write $X_{\eta_B}$ for the
	fibre of $\pi$ over the generic point of $B$.
	The \emph{degeneration divisor} $\Delta_\pi\subseteq S$
	is the reduced sum of the prime divisors $B$ on $S$
	for which $X_{\eta_B}$ is singular
	\cite[\S 3.4]{BenoistPirutka2026}.
	
	Following Skorobogatov \cite[\S 1]{Skorobogatov2015},
	we call $X_{\eta_B}$ \emph{split} if it has a geometric
	component of multiplicity one defined over $\RR(B)$.
	We denote by $\Ram(F)$ the reduced sum of the prime
	divisors $B$ on $S$ for which $X_{\eta_B}$ is not split.
	Since $S$ is normal and $F$ is geometrically integral,
	all fibres of $\pi$ are geometrically connected by Stein
	factorization. Every smooth fibre is therefore geometrically
	irreducible and hence split.
	In particular,
	\[
	\Ram(F)\subseteq\Delta_\pi.
	\]
	A smooth conic over a field is always split as a
	fibre. It is called a \emph{split conic} if it has a point over this field, which makes it isomorphic to the projective line
	\cite[\S 6.1]{BergEtAl2024}.
	
	\medskip
	
	For any prime divisor $B$ on $S$, the restriction of $\pi$
	to $\Spec\OOO_{S,\eta_B}$ is a regular proper model of $F$,
	flat since $\OOO_{S,\eta_B}$ is a discrete valuation ring
	and $X$ is integral. By
	\cite[Corollary~10.1.13]{ColliotTheleneSkorobogatov2021},
	whether $X_{\eta_B}$ is split depends only on the birational
	equivalence class of $F$. Thus $\Ram(F)$ depends only on $F$
	and the base $S$. In particular, every automorphism of $S$
	that lifts to a birational selfmap of $X$ preserves $\Ram(F)$.
	
	\begin{Remark}\label{rem: standard conic bundles}
		The local description of conics in
		\cite[\S 10.2.1]{ColliotTheleneSkorobogatov2021} identifies
		$\Ram(F)$ with the ramification divisor of the Brauer class
		of $F$, denoted by $R$ in
		\cite[Lemma~3.11]{BenoistPirutka2026}.
		If $\pi$ is a \emph{standard conic bundle}, i.e., if
		$\pi$ is flat, $\rho(X/S)=1$ and $\Delta_\pi$ has
		strict normal crossings, then
		\[
		\Ram(F)=\Delta_\pi
		\]
		by \cite[Definition~3.9 and Lemma~3.11]{BenoistPirutka2026}.
	\end{Remark}
	
	Since $S$ is geometrically integral,
	$\KK=\CC(S_{\CC})=\LL(i)$ is a quadratic extension of $\LL$.
	Write $\sigma$ for complex conjugation, the nontrivial
	element of $\Gal(\KK/\LL)$.
	By \cite[Proposition~1.1.9]{ColliotTheleneSkorobogatov2021},
	$F$ splits over $\KK$, i.e., $F_{\KK}\simeq\PP^1_{\KK}$,
	if and only if $F$ is isomorphic over $\LL$ to a conic
	of the form
	\[
	F_q=\{u^2+v^2=qw^2\},\qquad q\in\LL^*.
	\]
	
	The following proposition is a geometric reformulation of
	the classical residue formula for quaternion algebras
	\cite[p.~32, (1.18)]{ColliotTheleneSkorobogatov2021}.
	For a more general statement concerning fibrations in
	Severi--Brauer varieties, see
	\cite[Lemma~2.4]{Loughran2018}.
	
	\begin{Proposition}\label{prop: real conic ramification}
		Suppose that $F\simeq F_q$ and let $B$ be a prime divisor
		on $S$. Then the following assertions hold.
		\begin{enumerate}
			\item\label{eq:real-conic-residue} We have
			$B\subseteq\Ram(F)$ if and only if $B_{\CC}$ is
			irreducible and $\ord_B(q)$ is odd.
			
			\item Suppose that $B_{\CC}$ is irreducible.
			Then $B$ does not occur in $\Ram(F)$ if and only if
			$\pi_{\CC}^*B_{\CC}$ has a real component of
			multiplicity one dominating $B_{\CC}$.
		\end{enumerate}
	\end{Proposition}
	\begin{proof}
		To prove \textup{(i)}, let $t$ be a local parameter along
		$B$ and write $q=t^{2m+\varepsilon}a$, where $m\in\ZZ$,
		$\varepsilon\in\{0,1\}$ and $a$ is a unit in
		$R=\OOO_{S,\eta_B}$. Setting $w'=t^mw$, we obtain
		the equation $u^2+v^2=t^\varepsilon a(w')^2$.
		This equation defines a regular surface in $\PP^2_R$.
		Indeed, for $\varepsilon=0$ the special fibre is smooth.
		For $\varepsilon=1$ it consists of two geometric lines
		$u=\pm iv$, and the surface is regular at their intersection
		since $ta$ is a local parameter.
		By \cite[Corollary~10.1.13]{ColliotTheleneSkorobogatov2021},
		$X_{\eta_B}$ is split if and only if the special fibre
		of this surface is split.
		
		If $\varepsilon=0$, the special fibre is always split.
		If $\varepsilon=1$, it is non-split if and only if the
		two lines are conjugate over $\RR(B)$, that is, if and
		only if $i\notin\RR(B)$. The latter condition is equivalent
		to the irreducibility of~$B_{\CC}$. Thus $B\subseteq\Ram(F)$
		if and only if $\ord_B(q)$ is odd and $B_{\CC}$ is
		irreducible, proving \textup{(i)}.
		
		\medskip
		
		For \textup{(ii)}, if $X_{\eta_B}$ is split, then
		$\pi^*B$ has a geometrically irreducible component
		of multiplicity one dominating $B$. Its complexification
		is the required real component of $\pi_{\CC}^*B_{\CC}$. Conversely, let $T$ be a real component of
		$\pi_{\CC}^*B_{\CC}$ dominating $B_{\CC}$, and let $m$
		be its multiplicity. Put $z=(u+iv)/w$ in $\CC(X_{\CC})$.
		Since $\pi_{\CC}^*q=z\sigma(z)$ and $\sigma(T)=T$, we have
		\begin{equation}\label{eq:invariant-component}
			m\,\ord_B(q)=\ord_T(\pi_{\CC}^*q)=2\ord_T(z).
		\end{equation}
		If $m=1$, then $\ord_B(q)$ is even, and the assertion
		follows from \textup{(i)}.
	\end{proof}
	
	\begin{Corollary}\label{cor: geometric ramification criterion}
		Let $\pi\colon X\to S$ be a real conic bundle over a
		smooth projective surface $S$, with generic fibre $F$.
		Then $\pi$ satisfies condition~\textup{(ii)} of
		Theorem~\ref{thm:real-threefold-classification}
		if and only if $F$ splits over $\KK$ and
		$\Ram(F)=0$. In particular, this condition is independent
		of the choice of smooth projective model over $S$.
	\end{Corollary}
	\begin{proof}
		Assume that \textup{(ii)} holds. The rational section of
		$\pi_{\CC}$ gives a $\KK$-point of $F$, so $F$ splits
		over $\KK$.
		Suppose that a prime divisor $B$ occurs in $\Ram(F)$.
		By Proposition~\ref{prop: real conic ramification}\textup{(i)},
		$B_{\CC}$ is irreducible. By part~\textup{(ii)} of the
		same proposition, $\pi_{\CC}^*B_{\CC}$ has no real component
		of multiplicity one dominating $B_{\CC}$, a contradiction.
		Thus $\Ram(F)=0$.
		
		Conversely, suppose that $F$ splits over $\KK$ and
		$\Ram(F)=0$. Then $\pi_{\CC}$ admits a rational
		section. Let $C\subset S_{\CC}$ be a real irreducible
		curve. It descends to a prime divisor $B$ on $S$, so
		$C=B_{\CC}$. Since $B$ does not occur in $\Ram(F)$,
		Proposition~\ref{prop: real conic ramification}\textup{(ii)}
		shows that $\pi_{\CC}^*C$ has a real component of
		multiplicity one dominating $C$. This proves \textup{(ii)}.
	\end{proof}
	
	\begin{Remark}\label{lem: real conic model}
		By Proposition~\ref{prop: real conic ramification}\textup{(i)},
		we have $\Ram(F_q)=0$ if and only if
		\[
		\operatorname{div}_{S_{\CC}}(q)=D+\sigma D
		\]
		for some divisor $D$ on $S_{\CC}$. Indeed, since $q$ is
		real, the two members of each conjugate pair occur with
		the same coefficient. Such a decomposition therefore
		exists precisely when every real prime divisor occurs
		with even coefficient.
	\end{Remark}
	
	\begin{Example}\label{ex: real conic residues}
		Consider the conic bundle $\pi\colon X\to\PP^1_{\RR}$
		obtained from the one in \cite[\S 4.A, pp.~3665--3666]{CMYZ2026}
		with $r=1$, $\varepsilon_1=-1$ and $\varepsilon_2=1$
		by the base change $t\mapsto t^2$.
		In the affine coordinate $t$ it is given by
		\[
		u^2+v^2=(1-t^4)w^2.
		\]
		The fibre at infinity is unchanged by the base change.
		It is a smooth conic without real points, hence split
		as a fibre but non-split as a real conic.
		Let $p_\pm$ be the points $t=\pm1$ and $p$ the closed
		point of degree two defined by $t^2+1=0$. Each fibre over
		$p_\pm$ consists of two lines exchanged by complex conjugation,
		whereas the two lines over $p$ are individually defined
		over $\RR(p)=\CC$. Thus
		\[
		\Delta_\pi=p_++p_-+p,\qquad \Ram(F)=p_++p_-.
		\]
		The latter equality also follows from
		Proposition~\ref{prop: real conic ramification}\textup{(i)}.
		Indeed, the function $q=1-t^4$ has a simple zero at
		each of these three points and a pole of order four
		at infinity, but $p_{\CC}$ is reducible.
		
		\medskip
		
		To illustrate the role of multiplicities in
		Proposition~\ref{prop: real conic ramification}\textup{(ii)},
		blow up the intersection point of the two lines in
		the fibre over $p_+$. Denote the resulting conic bundle by
		$\widetilde\pi\colon\widetilde X\to\PP^1_{\RR}$.
		The exceptional curve $E$ is real, but it occurs in
		the new fibre with multiplicity two,
		since both lines pass through the centre of the blowup.
		The strict transforms of the two lines are still exchanged
		by complex conjugation. Thus the new fibre is again
		non-split (see Figure~\ref{fig:real-conic-fibres}).
		
		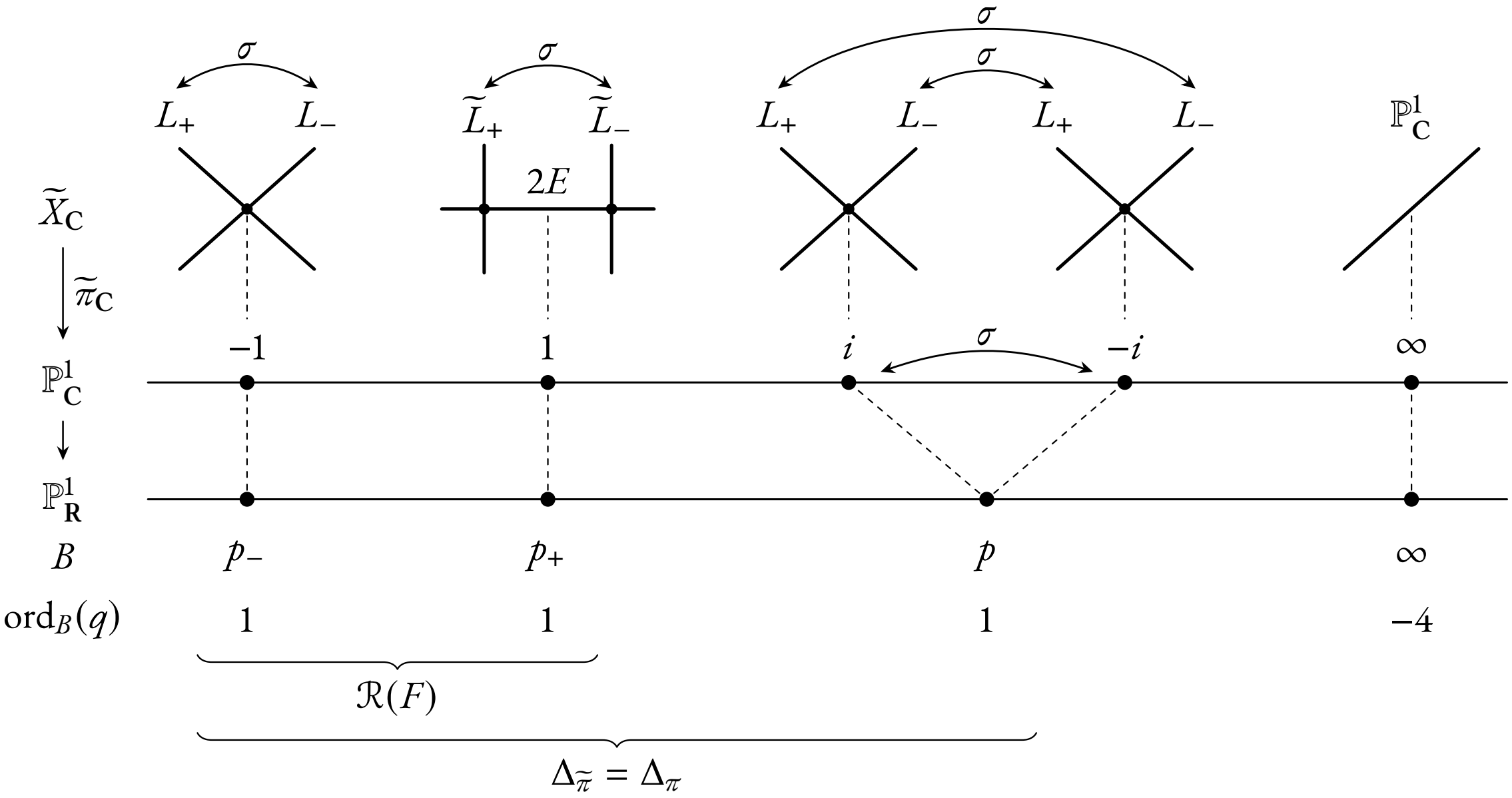
\begin{figure}[htbp]
			\centering
			\begin{tikzpicture}[
				x=1pt,y=1pt,line cap=round,line join=round,
				font=\fontsize{10.95}{13}\selectfont,
				every node/.style={inner sep=0pt},
				component/.style={line width=.95pt},
				projection/.style={line width=.42pt,dash pattern=on 1.6pt off 2pt},
				arrow/.style={line width=.48pt,-{Stealth[length=4pt,width=3.4pt]}},
				exchange/.style={line width=.54pt,
					{Stealth[length=4pt,width=3.5pt]}-{Stealth[length=4pt,width=3.5pt]}},
				under/.style={line width=.44pt,decorate,
					decoration={brace,mirror,amplitude=4pt}}]
				\foreach \x in {69,239,317}{
					\begin{scope}[shift={(\x,0)}]
						\draw[component] (-19,156)--(19,122);
						\draw[component] (-19,122)--(19,156);
						\node at (-20,165) {$L_+$};
						\node at (20,165) {$L_-$};
						\fill (0,139) circle[radius=1.6pt];
					\end{scope}
				}
				\draw[exchange] (49,173) to[bend left=34]
				node[above=1.5pt] {$\sigma$} (89,173);
				
				\begin{scope}[shift={(154,0)}]
					\foreach \x/\sign in {-18/+,18/-}{
						\draw[component] (\x,121)--(\x,157);
						\fill (\x,139) circle[radius=1.6pt];
						\node at (\x,165) {$\widetilde L_{\sign}$};
					}
					\draw[component] (-30,139)--(30,139);
					\node at (0,147) {$2E$};
					\draw[exchange] (-18,173) to[bend left=36]
					node[above=1.5pt] {$\sigma$} (18,173);
				\end{scope}
				
				\draw[exchange] (219,173) .. controls (247,195) and (309,195) ..
				node[above=1.5pt] {$\sigma$} (337,173);
				\draw[exchange] (259,173) to[bend left=26]
				node[above=1.5pt] {$\sigma$} (297,173);
				
				\draw[component] (379,122)--(417,156);
				\node at (398,165) {$\PP^1_{\CC}$};
				
				\node at (17,139) {$\widetilde X_{\CC}$};
				\node at (17,90) {$\PP^1_{\CC}$};
				\node at (17,57) {$\PP^1_{\RR}$};
				\draw[arrow] (17,128)--node[right=3pt] {$\widetilde\pi_{\CC}$} (17,102);
				\draw[arrow] (17,79)--(17,68);
				\foreach \y in {90,57}
				\draw[line width=.57pt] (41,\y)--(425,\y);
				\foreach \x/\a/\b in {69/{-1}/69,154/1/154,239/i/278,317/{-i}/278,398/\infty/398}{
					\draw[projection] (\x,137)--(\x,108);
					\node at (\x,100) {$\a$};
					\draw[projection] (\x,90)--(\b,57);
					\fill (\x,90) circle[radius=2.1pt];
				}
				\draw[exchange] (248,93) to[bend left=19]
				node[above=1.5pt] {$\sigma$} (308,93);
				
				\node at (17,41) {$B$};
				\node at (17,23) {$\ord_B(q)$};
				\foreach \x/\lab/\m in {69/{p_-}/1,154/{p_+}/1,278/p/1,398/\infty/{-4}}{
					\fill (\x,57) circle[radius=2.1pt];
					\node at (\x,41) {$\lab$};
					\node at (\x,23) {$\m$};
				}
				\draw[under] (55,13)--(168,13) node[midway,below=7pt] {$\Ram(F)$};
				\draw[under] (55,-9)--(292,-9) node[midway,below=7pt]
				{$\Delta_{\widetilde\pi}=\Delta_\pi$};
			\end{tikzpicture}%
			\caption{The fibres in Example~\ref{ex: real conic residues} after
				blowing up the node over $p_+$. Since $p_{\CC}$ consists
				of two points, $p$ does not occur in $\Ram(F)$ even though
				$\ord_p(q)=1$ (Proposition~\ref{prop: real conic ramification}\textup{(i)}).
				Over $p_+$, conjugation exchanges the strict transforms of
				$L_\pm=\{u=\pm iv\}$. The only real component, $E$, has
				multiplicity two, so $p_+$ remains in $\Ram(F)$ by
				part~\textup{(ii)}.}
			\label{fig:real-conic-fibres}
		\end{figure}
		
		Finally, consider the smooth projective double cover
		$C\to\PP^1_{\RR}$ given by $z^2=t^2-1$, branched at
		$p_+$ and $p_-$, and let $F_C$ be the conic obtained
		from $F$ by extension of scalars to $\RR(C)$.
		Putting $h=z(t+i)$, we have
		\[
		q=-h\sigma(h),\qquad
		\operatorname{div}_{C_{\CC}}(q)=D+\sigma D,
		\qquad D=\operatorname{div}_{C_{\CC}}(h).
		\]
		Thus $\Ram(F_C)=0$ by Remark~\ref{lem: real conic model}.
		In fact, dividing $u+iv$ by $h$ gives the constant conic
		\[
		Q=\{u^2+v^2+w^2=0\}\subseteq\PP^2_{\RR}.
		\]
		Hence $C\times Q\to C$ is a smooth model of $F_C$.
		Over $\CC$ this is a trivial $\PP^1$-bundle.
	\end{Example}
	
	\subsection{Translations of the base}\label{sec:ramification-translations}
	
	Suppose now that the base $S$ of our real conic bundle
	$\pi\colon X\to S$ is a torsor under an abelian surface $A$.
	Since $S$ is non-uniruled, $\pi$ is the MRC fibration.
	Recall that for a real abelian variety $A$ of dimension $d$,
	the identity component of $A(\RR)$ in the real topology is
	\[
	A(\RR)^\circ\simeq(\Sphere^1)^d,
	\]
	and $A(\RR)/A(\RR)^\circ$ is a finite elementary abelian
	$2$-group \cite[Proposition~1.1]{GrossHarris}.
	
	\begin{Proposition}\label{prop: invariant NS real Jordan}
		If $\Ram(F)\ne0$ or $\sigma$ acts trivially on
		$\NS(S_{\CC})$, then $\Bir_{\RR}(X)$ is Jordan.
	\end{Proposition}
	\begin{proof}
		Let $G\subseteq\Bir_{\RR}(X)$ be finite and put $B=S$ in
		\eqref{eq: short exact}. As in the proof of
		Proposition~\ref{prop:threefold-nonabelian-mrc-base},
		$G_B\cap A(\RR)$ has bounded index in $G_B$.
		Passing to its inverse image in $G$, we may assume that
		$G_B$ consists of real translations. Each of them lifts
		to a birational selfmap of $X$ and hence preserves
		$D=\Ram(F)$ by \S\ref{sec:degenerate-fibres}.
		Put $P=\operatorname{Stab}_A(D)^\circ$. Since $P(\RR)^\circ$
		has finite index in $\operatorname{Stab}_A(D)(\RR)$,
		we may further assume that
		\[
		G_B\subseteq P(\RR)^\circ\simeq(\Sphere^1)^{\dim P}.
		\]
		If $D\ne0$, then $P\ne A$ by transitivity of $A_{\CC}$
		on $S_{\CC}$. Thus $\dim P\leq 1$, so $G_B$ is cyclic
		and Corollary~\ref{cor:conic-cyclic-base} gives the result.
		
		\medskip
		
		We may therefore assume that $D=0$, so $P=A$, and that
		$\sigma$ acts trivially on $\NS(S_{\CC})$.
		Since $G_B\subseteq A(\RR)^\circ\simeq(\Sphere^1)^2$,
		the group $G_B$ is abelian and generated by at most two
		elements. If $|G_F|\leq 60$, the assertion follows
		from \cite[Lemma~2.8]{ProkhorovShramov2014}.
		
		\medskip
		
		Assume $|G_F|>60$. By Klein's classification, $G_F$ is
		cyclic or dihedral. In the first case put $H=G_F$, and
		in the second let $H$ be the rotation subgroup.
		In either case $H$ is a characteristic cyclic subgroup
		of $G_F$ of order greater than two.
		Let $h$ be a generator of $H$.
		Over $\overline{\KK}$, choose a coordinate $z$ on
		$F_{\overline{\KK}}\simeq\PP^1_{\overline{\KK}}$ in which
		$h$ acts by $z\mapsto\zeta z$, where $\zeta\in\CC$
		is a primitive root of unity of order $|H|$.
		We claim that the two fixed points of $h$ are $\KK$-rational.
		Indeed, if some $\tau\in\Gal(\overline{\KK}/\KK)$ interchanged
		$0$ and $\infty$, we would have $\tau(z)=c/z$ for some
		$c\in\overline{\KK}^*$. Since $\tau$ commutes with $h$
		and fixes $\zeta$, the equality $h(z)=\zeta z$ implies $\zeta^2=1$, contrary to $|H|>2$.
		
		\medskip
		
		Since $H$ is normal in $G$, the semilinear action of $G$
		on $F_{\KK}$ preserves the pair of fixed points of $H$.
		Passing to a subgroup of index at most two, we may assume
		that $G$ fixes both points. We now have $G_F=H$, since
		in the dihedral case every reflection interchanges them.
		Regularize the action of $G$ on $X$ and resolve the
		graph of $\pi$ equivariantly, keeping the notation
		$\pi\colon X\to S$ for the resulting morphism between
		smooth projective varieties.
		This does not change the generic fibre or the induced
		semilinear action of $G$ up to equivariant isomorphism,
		since every birational map between smooth projective
		curves is an isomorphism.
		Let $s\colon S_{\CC}\dashrightarrow X_{\CC}$
		be the $G$-equivariant rational section corresponding
		to the fixed point $0$, and let $U\subseteq S_{\CC}$ be
		its domain of definition. Since $S_{\CC}$ is a smooth
		surface and $X_{\CC}$ is projective, the indeterminacy
		locus of $s$ is finite. Moreover, $U$ is $G_B$-invariant
		by equivariance of $s$.
		
		Consider the normal bundle $\mathcal N_s$ of the section
		$s\colon U\to X_{\CC}$, defined by the $G$-equivariant
		exact sequence of vector bundles on $U$
		\[
		0\longrightarrow T_U
		\xrightarrow{ds}s^*T_{X_{\CC}}
		\longrightarrow\mathcal N_s\longrightarrow0.
		\]
		Since $\pi_{\CC}\circ s=\mathrm{id}_U$, this sequence
		splits by $d\pi_{\CC}$. Thus $\mathcal N_s$ is a line
		bundle whose generic fibre is naturally identified
		with $T_0F_{\KK}$.
		As $S_{\CC}$ is smooth and $S_{\CC}\setminus U$
		is finite, $\mathcal N_s$ extends uniquely up to
		isomorphism to a line bundle $\LLL$ on~$S_{\CC}$.
		By Hartogs' theorem, the isomorphisms defining the
		$G$-action extend uniquely as well.
		Since $h$ acts on $T_0F_{\KK}$ by multiplication by
		a primitive root of unity of order $|H|$, the action
		of $H$ on $\LLL$ is faithful. As $G_F=H$, the action
		of $G$ on $\LLL$ is faithful as well.
		
		\medskip
		
		Let $a,b\in G_B$ and choose lifts $g_a,g_b\in G$.
		By definition, $[g_a,g_b]$ acts on $\LLL$ by
		multiplication by $e_{\LLL}(a,b)$.
		By hypothesis, $\sigma\LLL$ and $\LLL$ are algebraically
		equivalent, so their commutator pairings coincide by
		\S\ref{ex: Mumford theta}. Since $a,b$ are real,
		Galois equivariance gives
		\[
		\overline{e_{\LLL}(a,b)}
		=e_{\sigma\LLL}(a,b)=e_{\LLL}(a,b).
		\]
		Thus $e_{\LLL}(a,b)$ is a real root of unity, hence
		equal to $\pm1$. By bilinearity,
		$
		e_{\LLL}(2a,b)=e_{\LLL}(a,b)^2=1.
		$
		By faithfulness of the action on $\LLL$, it follows
		that $\rho^{-1}(2G_B)\subseteq Z(G)$. Since $G_B$
		is generated by at most two elements, we obtain
		\[
		[G:Z(G)]\leqslant[G_B:2G_B]\leqslant4.
		\]
	\end{proof}
	
	We will also need the following lemma on the descent of theta-actions.
	
	\begin{Lemma}\label{lem: real theta descent}
		Let $F\simeq F_q$ and suppose that
		\[
		\operatorname{div}_{S_{\CC}}(q)=D+\sigma D.
		\]
		Put $\LLL=\OOO_{S_{\CC}}(-D)$ and let
		$G\subseteq\ThetaG(\LLL)(\CC)$ be a finite subgroup
		whose image $H$ in $A(\CC)$ consists of real points.
		Then a subgroup of index at most two in $G$ acts
		faithfully on $X$ by real birational transformations.
		If $|H|$ is odd, this holds for $G$ itself.
	\end{Lemma}
	\begin{proof}
		Over $\KK$ the equation of $F_q$ factorizes as
		$(u+iv)(u-iv)=qw^2$. Thus $z=(u+iv)/w$ is a
		rational coordinate on $F_{\KK}\simeq\PP^1_{\KK}$.
		As in \S\ref{ex: Mumford theta}, we obtain a faithful
		birational action of $G$ on $X_{\CC}$ given by
		\[
		g\colon(x,z)\longmapsto(x+a_g,f_g(x)z),
		\]
		where $a_g\in H$ and multiplication by $f_g\in\KK^*$
		gives the isomorphism $\LLL\iso t_{a_g}^*\LLL$.
		In particular, $\operatorname{div}(f_g)=t_{a_g}^*D-D$.
		
		Let us determine which elements of $G$ are defined
		over $\RR$. Complex conjugation acts on
		$\CC(X_{\CC})=\KK(z)$ by
		\[
		\sigma(z)=\frac{u-iv}{w}=\frac qz.
		\]
		Since $a_g$ is real, $g^*$ commutes with $\sigma$
		on $\KK$. Thus $g$ is defined over $\RR$ if and only
		if $c_g=1$, where
		\begin{equation}\label{eq: real theta condition}
			c_g=\frac{\sigma(g^*z)}{g^*(\sigma z)}
			=\frac{q f_g\sigma(f_g)}{t_{a_g}^*q}.
		\end{equation}
		We have
		\[
		\operatorname{div}(c_g)
		=(t_{a_g}^*-1)(D+\sigma D-\operatorname{div}(q))=0.
		\]
		Thus $c_g$ is constant since $S_{\CC}$ is projective,
		and real since $\sigma(c_g)=c_g$.
		The composition law $f_{gg'}=f_{g'}\,t_{a_{g'}}^*f_g$
		gives $c_{gg'}=c_gc_{g'}$. Since $G$ is finite,
		we have $c_g=\pm1$ for every $g\in G$.
		Hence the elements defined over $\RR$ form a subgroup
		of index at most two in $G$. Put $m=|H|$. For every $g\in G$, the element
		$g^m$ is a scalar $\zeta\in\CC^*$ of finite order.
		Thus
		\[
		c_g^m=c_{g^m}=\zeta\overline\zeta=1.
		\]
		If $m$ is odd, it follows that $c_g=1$ for every
		$g\in G$, as required.
	\end{proof}
	
	We are now ready to prove Theorem~\ref{thm:real-threefold-classification}.
	
	\begin{proof}[Proof of Theorem~\ref{thm:real-threefold-classification}]
		Suppose that $\Bir_{\RR}(X)$ is not Jordan.
		By Theorem~\ref{thm:threefold-reduction} and uniqueness of
		the minimal model of a non-uniruled surface, $S$ is a torsor
		as in \textup{(i)} and the generic conic $F$ splits over
		$\KK$. Proposition~\ref{prop: invariant NS real Jordan}
		applied to a smooth projective resolution of $\pi$ gives
		\textup{(iii)} and $\Ram(F)=0$. Thus \textup{(ii)} follows
		from Corollary~\ref{cor: geometric ramification criterion}.
		
		\medskip
		
		Conversely, assume \textup{(i)}--\textup{(iii)}.
		By Corollary~\ref{cor: geometric ramification criterion}
		and Remark~\ref{lem: real conic model}, we may write
		$F\simeq F_q$ with
		$
		\operatorname{div}_{S_{\CC}}(q)=D+\sigma D.
		$		
		We claim that $D$ can be chosen so that, for
		$\LLL=\OOO_{S_{\CC}}(-D)$, the homomorphism
		\[
		\phi_{\LLL}\colon A_{\CC}\longrightarrow\Pic^0(S_{\CC}),
		\qquad a\longmapsto t_a^*\LLL\otimes\LLL^{-1},
		\]
		introduced in \S\ref{ex: Mumford theta}, is an isogeny.
		Indeed, identifying $S_{\CC}$ with $A_{\CC}$ by a
		complex point, we have
		\[
		\deg\phi_{\LLL}=\chi(\LLL)^2
		=\left(\frac{D^2}{2}\right)^2
		\]
		by \cite[Theorem~13.3]{Milne1986}.
		Thus it suffices to show that $D^2\ne0$.
		By \textup{(iii)} we may assume that $[D]\ne0$ in
		$\NS(S_{\CC})$. Indeed, otherwise replace $D$ by
		$D+B-\sigma B$ for a divisor $B$ whose class is moved
		by $\sigma$. This leaves $D+\sigma D$ unchanged.
		Since $\sigma D\sim-D$, the divisor $D$ is orthogonal
		to every real divisor, in particular to a hyperplane
		section defined over $\RR$. As $\NS(S_{\CC})$ is
		torsion-free \cite[Corollary~12.8]{Milne1986}, the
		Hodge index theorem gives $D^2<0$, proving the claim.
		
		\medskip
		
		Now put $d=\deg\phi_{\LLL}=|K(\LLL)(\CC)|$.
		Let $p$ be an odd prime not dividing $d$ and put
		$\LLL_p=\LLL^{\otimes p}$ and $H=A[p](\RR)$. 
		Since $p$ is odd and $A(\RR)/A(\RR)^\circ$ is a
		$2$-group, we have
		\[
		H=A(\RR)^\circ[p]\simeq(\ZZ/p\ZZ)^2
		\]
		by \S\ref{sec:ramification-translations}.
		Since $\phi_{\LLL_p}=\phi_{\LLL}\circ[p]$, we have
		$H\subseteq K(\LLL_p)(\CC)$.
		We claim that the commutator pairing $e=e_{\LLL_p}$
		is non-degenerate on $H$. Since
		$\sigma\LLL_p\simeq\LLL_p^{-1}$, Galois equivariance
		and multiplicativity of theta pairings give
		\[
		e(\sigma a,\sigma b)=\overline{e(a,b)}^{-1}=e(a,b)
		\]
		for all $a,b\in K(\LLL_p)(\CC)$, as the values of $e$
		are roots of unity. Let $0\ne a\in H$. By non-degeneracy of $e$ on
		$K(\LLL_p)(\CC)$, there
		exists $b\in K(\LLL_p)(\CC)$ such that $e(a,b)\ne1$.
		Since $pb\in K(\LLL)(\CC)$, we have $pdb=0$. Hence
		\[
		b'=d(b+\sigma b)\in H,\qquad
		e(a,b')=e(a,b)^{2d}\ne1,
		\]
		since $e(a,b)$ has order $p$ and $p$ is odd and
		prime to $d$. This proves the claim.
		
		\medskip
		
		By \S\ref{ex: abstract Heisenberg}, the inverse image
		of $H$ in $\ThetaG(\LLL_p)(\CC)$ contains a subgroup
		$G\simeq\Heis_p$ mapping onto $H$ with kernel $\mu_p$. Since $p$ is odd, the conics $F_q$ and
		$F_{q^p}$ are isomorphic over $\RR(S)$. We have
		\[
		\operatorname{div}_{S_{\CC}}(q^p)=pD+\sigma(pD).
		\]
		Since $|H|=p^2$ is odd, Lemma~\ref{lem: real theta descent}
		applied to $q^p$, $pD$ and $G$ gives an embedding
		$
		\Heis_p\hookrightarrow\Bir_{\RR}(X).
		$
		As $\Jord(\Heis_p)=p$ and $p$ can be arbitrarily
		large, this finishes the proof.
	\end{proof}
	
	\subsection{The Jordan property is not invariant under Galois twists}\label{sec:real-examples} 
	
	\begin{proof}[Proof of Corollary~\ref{cor:real-forms}]
		Let $E$ be the real elliptic curve $y^2=x^3+x+1$.
		Its discriminant is negative, so $E(\RR)$ is connected
		\cite[Exercise~6.7(b)]{Silverman}. Since
		$j(E)=6912/31$ is not an algebraic integer, $E$ has
		no complex multiplication
		\cite[Theorem~II.6.1]{Silverman1994}.
		Put
		\begin{equation}\label{eq: threefold examples}
		A_1=E\times E,\qquad A_2=\Res_{\CC/\RR}(E_{\CC}),
		\qquad X_i=A_i\times\PP^1_{\RR}.
		\end{equation}
		Both threefolds are real forms of
		$E_{\CC}^2\times\PP^1_{\CC}$.
		Since $A_1(\RR)=E(\RR)^2$ and $A_2(\RR)\simeq E(\CC)$
		are both two-dimensional tori, $X_i(\RR)$ is
		diffeomorphic to $(\Sphere^1)^3$ for $i=1,2$.
		
		\medskip
		
		Since $E$ has no complex multiplication, the Picard
		number of $E_{\CC}^2$ is three
		\cite[Chapter~2, Proposition~7.1(b), p.~60]{BirkenhakeLange1999}.
		The two factor classes and the diagonal form a basis
		of $\NS(E_{\CC}^2)$, since their intersection matrix
		has determinant two.
		On $(A_1)_{\CC}$ all three curves are real.
		On $(A_2)_{\CC}$ complex conjugation acts by
		$(x,y)\mapsto(\overline y,\overline x)$ and hence
		exchanges the two factor classes.
		Both MRC fibrations $X_i\to A_i$ are trivial
		$\PP^1$-bundles, so
		Theorem~\ref{thm:real-threefold-classification}
		gives the result.
	\end{proof}
	
\begin{Remark}\label{rem: real classification conditions}
	The three conditions of
	Theorem~\ref{thm:real-threefold-classification}
	are independent. We retain the notation of the
	preceding proof. In particular, $E$ is the real elliptic
	curve given by $y^2=x^3+x+1$, with origin~$O$ at infinity.
	The threefold $X_1=A_1\times\PP^1$ in
	\eqref{eq: threefold examples} satisfies
	\textup{(i)} and \textup{(ii)}, but fails \textup{(iii)}.
	
	\medskip
	
	To obtain an example where only \textup{(ii)} fails,
	recall that complex conjugation acts on
	$(A_2)_{\CC}=E_{\CC}^2$ by
	$(a,b)\mapsto(\overline b,\overline a)$.
	Thus the addition map descends to a homomorphism
	$s\colon A_2\to E$ over $\RR$. Note that
	$s_{\CC}=\operatorname{pr}_1\circ\alpha$,
	where $\alpha$ is the automorphism of $E_{\CC}^2$
	given by $(a,b)\mapsto(a+b,a)$.
	Let $x\in\RR(E)^*$ be the first coordinate function
	in the above Weierstrass equation. Put $q=s^*x$ and
	consider a conic bundle $\pi\colon X\to A_2$ with
	generic fibre $F=\{u^2+v^2=qw^2\}$.
	Since $\operatorname{div}_E(x)=[P]+[-P]-2[O]$,
	where $P=(0,1)$, and the fibres of $s$ are
	geometrically integral,
	Proposition~\ref{prop: real conic ramification} gives
	\[
	\Ram(F)=s^{-1}(P)+s^{-1}(-P).
	\]
	Thus \textup{(ii)} fails, although the point $[1:i:0]$
	gives a rational section of $\pi_{\CC}$.
	Moreover, a general translation of $A_2$ does not
	lift to a birational selfmap of $X$, since it does
	not preserve $\Ram(F)$.
	
	\medskip
	
	Finally, consider the double cover $f\colon B\to E$
	obtained by adjoining $\sqrt{x}$ to $\RR(E)$.
	It is branched precisely at $P$ and $-P$.
	By the Hurwitz formula, $B$ has genus two.
	An affine equation for $B$ is $y^2=t^6+t^2+1$,
	where $t^2=x$.
	Put $S=A_2\times_E B$ and let $g\colon S\to A_2$
	be the natural projection. The automorphism $\alpha$
	above induces an isomorphism
	$S_{\CC}\simeq B_{\CC}\times E_{\CC}$.
	In particular, $\kappa(S)=1$, so \textup{(i)} fails.
	Since $g^*q=t^2$, the pullback of $\pi$ is birational
	over $S$ to $S\times\PP^1$, so \textup{(ii)} holds.
	Let $F_1,F_2$ be the two factor divisors on
	$(A_2)_{\CC}$. By the projection formula,
	$(g^*F_1)^2=0$ and $g^*F_1\cdot g^*F_2=2$.
	Hence $g^*F_1$ and $g^*F_2$ are numerically
	inequivalent. Since complex conjugation exchanges
	them, \textup{(iii)} also holds.
\end{Remark}
	
	\section{Birational diffeomorphisms of real fourfolds}\label{sec:birdiff-proof}
	
	Let $E$ be a complex elliptic curve with origin~$O$ and put
	$A=\Res_{\CC/\RR}E$. By Theorem~\ref{thm:threefold-reduction}
	and Corollary~\ref{prop: real threefold birdiff Jordan},
	the group $\Bir_{\RR}(A\times\PP^1_{\RR})$ is not Jordan,
	but its subgroup of birational diffeomorphisms is Jordan.
	We first locate the real points of indeterminacy of the
	transformations constructed in the proof of that theorem.
	
	For $m\geq2$, put $\LLL_m=\OOO_E(m[O])$. Recall from
	\S\ref{ex: Mumford theta} that the theta group of $\LLL_m$
	contains a copy of $\Heis_m$. Suppose for the moment that
	$m$ is odd. In the natural trivialization of $\LLL_m$ over
	$E\setminus\{O\}$, each $g\in\Heis_m$ acts by
	$(x,\xi)\mapsto(x+a_g,f_g(x)\xi)$, where $a_g\in E[m](\CC)$
	and $f_g\in\CC(E)^*$ satisfies
	$\operatorname{div}(f_g)=m[O]-m[-a_g]$.
	Viewing $\CC$ as a two-dimensional real vector space, we
	identify its real projectivization with the unit circle
	via $\RR\xi\mapsto\xi/\overline\xi$ for $\xi\in\CC^*$.
	Thus the induced map on $E(\CC)\times\Sphere^1$ is given by
	\[
	g\colon(x,z)\longmapsto
	\left(x+a_g,\frac{f_g(x)}{\overline{f_g(x)}}z\right)
	\]
	wherever $f_g$ is regular and nonzero. In particular,
	a central scalar $\zeta\in\mu_m$ acts by $z\mapsto\zeta^2z$,
	so the induced action is faithful for odd~$m$.
	
	Suppose that $a_g\ne O$ and let $x_0$ be either $O$ or $-a_g$.
	In a local parameter $t$ at $x_0$, write $f_g=t^ru$,
	where $r=\pm m$ and $u(0)\ne0$. Along the ray
	$t=\rho e^{i\theta}$ we have
	\[
	\lim_{\rho\to0^+}\frac{f_g(t)}{\overline{f_g(t)}}
	=e^{2ir\theta}\frac{u(0)}{\overline{u(0)}}.
	\]
	For every fixed $z\in\Sphere^1$, the limit of $g(x,z)$
	along this ray depends on $\theta$. Thus $g$ admits no
	continuous extension to $(x_0,z)$ in the Euclidean topology.
	Hence the real indeterminacy locus of $g$ consists
	precisely of the two circles over $O$ and $-a_g$.
	
	\medskip
	
	We now replace $\PP^1_{\RR}$ by the real quadric surface
	$Q=\Res_{\CC/\RR}\PP^1_{\CC}$ and adapt the construction
	of Csik\'os, Pyber and Szab\'o
	\cite[Propositions~1 and~2]{CsikosPyberSzabo2014}
	to obtain birational diffeomorphisms of $X=A\times Q$.
	The idea is to compactify the total space of $\LLL_m$
	by adding a section at infinity. This gives a ruled
	surface $Z_m$ on which $\Heis_m$ acts regularly and
	whose underlying smooth sphere bundle over the torus
	is trivial whenever $m$ is even. The key step is to
	realize such a trivialization algebraically after
	restriction of scalars, over a Zariski open subset of
	$A$ containing all its real points.
	For related constructions on algebraic varieties and
	compact manifolds, see
	\cite[Propositions~3.15 and~4.37]{Szabo2026}.
	
	\begin{Lemma}\label{lem: real ruled bundles}
		Let $B$ be a smooth projective complex variety and let
		$\LLL$ be a line bundle on $B$ admitting two global
		sections $a,b$ with no common zeros. Put
		\[
		S=\Res_{\CC/\RR}B,\qquad
		Z=\PP_B(\OOO_B\oplus\LLL^{\otimes2}),\qquad
		Y=\Res_{\CC/\RR}Z,
		\]
		where $\PP_B$ parametrizes lines.
		For every affine open subset $U\subseteq S$, the morphism
		$Y|_U\to U$ is isomorphic to the first projection
		$U\times Q\to U$. Moreover, $U$ can be chosen so that
		$U(\RR)=S(\RR)$.
	\end{Lemma}
	\begin{proof}
		Twisting by $\LLL^{-1}$ gives
		$Z\simeq\PP_B(\LLL^{-1}\oplus\LLL)$.
		Let $\MMM$ be the pullback of $\LLL$ by the first
		projection $S_{\CC}=B\times\overline B\to B$.
		Writing $a,b$ also for their pullbacks, we obtain
		an exact sequence on $U_{\CC}$
		\[
		0\longrightarrow\MMM^{-1}
		\xrightarrow{(a,b)^{\mathsf t}}\OOO_{U_{\CC}}^{\oplus2}
		\xrightarrow{(-b,a)}\MMM\longrightarrow0.
		\]
		Since $U_{\CC}$ is affine, we have
		$\operatorname{Ext}^1(\MMM,\MMM^{-1})\simeq
		H^1(U_{\CC},(\MMM^{-1})^{\otimes2})=0$
		by \cite[Th\'eor\`eme~1.3.1]{EGAIII1}.
		Hence the sequence splits and $\MMM^{-1}\oplus\MMM$
		is trivial on $U_{\CC}$. Projectivizing, we obtain
		an isomorphism
		\[
		\psi\colon U_{\CC}\times_B Z
		\iso U_{\CC}\times\PP^1_{\CC}.
		\]
		Since complex conjugation interchanges the two factors
		of $Y_{\CC}=Z\times\overline Z$ and of $Q_{\CC}$,
		the pair $(\psi,\overline\psi)$ descends to an
		isomorphism $Y|_U\iso U\times Q$ over~$U$.
		
		For any projective embedding $S\hookrightarrow\PP^N_{\RR}$,
		the open subset $U=S\setminus\{x_0^2+\cdots+x_N^2=0\}$
		is affine and satisfies $U(\RR)=S(\RR)$.
	\end{proof}
	
	\begin{proof}[Proof of Theorem~\ref{thm:birdiff}]
		We have $X(\RR)=E(\CC)\times\PP^1(\CC)$, which is
		diffeomorphic to $\mathbb{T}^2\times\Sphere^2$.
		For $m\geq2$, put
		\[
		Z_m=\PP_E(\OOO_E\oplus\LLL_m),\qquad
		Y_m=\Res_{\CC/\RR}Z_m.
		\]
		The action of $\Heis_m$ on the total space of $\LLL_m$
		extends to $Z_m$ and preserves the section at infinity.
		Restriction of scalars gives a faithful regular action
		of $\Heis_m$ on $Y_m$.
		
		\medskip
		
		For $n\geq2$, the linear system $|\LLL_n|$ is base
		point free by Riemann--Roch
		\cite[Corollary~II.5.5(c)]{Silverman}.
		Since $E$ is a curve, two general sections of $\LLL_n$
		have no common zeros. We apply
		Lemma~\ref{lem: real ruled bundles} with $B=E$ and
		$\LLL=\LLL_n$. Since $\LLL_n^{\otimes2}=\LLL_{2n}$,
		we obtain an isomorphism $Y_{2n}|_U\iso U\times Q=X|_U$
		for some open subset $U\subseteq A$ with $U(\RR)=A(\RR)$.
		This isomorphism induces a birational diffeomorphism
		$\varphi\colon Y_{2n}\dashrightarrow X$.
		Conjugating the action of $\Heis_{2n}$ by
		$\varphi$ yields an embedding
		$
		\Heis_{2n}\hookrightarrow\BirDiff_{\RR}(X).
		$
		This completes the proof.
	\end{proof}

	\bibliographystyle{amsalpha}
	\bibliography{Jordan_Galois}
\end{document}